\ifdefined\CompactProof
  \PassOptionsToClass{10pt}{amsart}
\else
  \PassOptionsToClass{11pt}{amsart}
\fi
\documentclass[a4paper,reqno]{amsart}
\ifdefined\CompactProof
  \usepackage[centering,textwidth=124mm,textheight=186mm,headheight=14pt,headsep=6mm]{geometry}
\else
  \usepackage[hcentering,textwidth=156mm,top=27mm,bottom=28mm,headheight=14pt,headsep=7mm]{geometry}
\fi
\usepackage[T1]{fontenc}
\usepackage[utf8]{inputenc}
\usepackage{lmodern}
\usepackage{amsmath,amssymb,mathtools}
\usepackage{microtype,booktabs,array,upquote}
\usepackage{float}
\usepackage{tikz}
\usetikzlibrary{arrows.meta}
\usepackage{xurl}
\usepackage[unicode,hidelinks,pdfauthor={Taifeng Yi},
  pdftitle={Every finite simple automorphic loop is a group},
  pdfsubject={Kinyon's conjecture on finite simple automorphic loops},
  pdfkeywords={automorphic loop, primitive permutation group, involution, Lean}]{hyperref}
\usepackage{bookmark}

\ifdefined\pdfglyphtounicode
  \pdfglyphtounicode{parenleftbig}{0028}
  \pdfglyphtounicode{parenrightbig}{0029}
  \pdfglyphtounicode{parenleftBig}{0028}
  \pdfglyphtounicode{parenrightBig}{0029}
  \pdfglyphtounicode{bracketleftbig}{005B}
  \pdfglyphtounicode{bracketrightbig}{005D}
  \pdfglyphtounicode{summationtext}{2211}
  \pdfglyphtounicode{summationdisplay}{2211}
  \pdfglyphtounicode{intersectiondisplay}{22C2}
  \pdfglyphtounicode{tildewide}{02DC}
  \pdfglyphtounicode{mapsto}{007C}
\fi

\newtheorem{theorem}{Theorem}[section]
\newtheorem{proposition}[theorem]{Proposition}
\newtheorem{lemma}[theorem]{Lemma}
\newtheorem{corollary}[theorem]{Corollary}
\theoremstyle{definition}

\newtheorem{example}[theorem]{Example}
\theoremstyle{remark}

\numberwithin{equation}{section}
\newcommand{\lean}[1]{\texttt{\detokenize{#1}}}
\allowdisplaybreaks[1]
\ifdefined\CompactProof
\fi
\title[Finite simple automorphic loops]{Every finite simple automorphic loop is a group}
\author{Taifeng Yi}
\address{Independent researcher, Singapore}
\email{taifeng@gao-cap.com}
\date{}

\begin{document}

\begin{abstract}
A loop has an identity and unique left and right division,
but multiplication need not be associative. In a group,
any sequence of left and right multiplications that fixes the identity
preserves products. Loops with this symmetry are called automorphic.
Even a six-element automorphic loop can be nonassociative.
We prove Kinyon's conjecture that every finite simple automorphic
loop is a group. It follows that the theorems of Lagrange and Cauchy
hold for all finite automorphic loops. A central step is to show that in a finite simple automorphic loop,
$cc=e$ forces $c(cx)=x$ for every $x$. The proof
is formalized in Lean~4 and avoids the classification of finite~simple~groups.
\end{abstract}

\maketitle

\section{Introduction}\label{sec:intro}

In a finite group, Lagrange's theorem follows by partitioning the
group into cosets. The same argument runs into trouble as soon as we
give up associativity. Even for a subloop $S$ of order two, two left
cosets can meet without coinciding. If $S=\{e,c\}$, then $xS$ and
$(xc)S$ both contain $xc$, but the second need not contain $x$.
This happens in the six-element loop of Example~\ref{base:dihedral}.

Automorphic loops retain a different feature of groups, the symmetry
under conjugation. To describe it, recall that a \emph{loop} has a
two-sided identity $e$ and that each of $ax=b$ and $ya=b$ has a unique
solution. Left and right multiplications are therefore permutations.
They generate the \emph{multiplication group}, and its elements fixing
$e$ are the \emph{inner mappings}. In a group these are precisely the
conjugations. Bruck and Paige~\cite{BP} studied loops in which every
inner mapping preserves the product. Such loops are called
\emph{automorphic}.

The condition constrains how associativity can fail.
For fixed $a,b$,
\[
                 (ab)\gamma(x)=a(bx)
\]
defines an inner mapping $\gamma$. In an automorphic loop every such
change of parentheses acts by an automorphism. Associativity would
force all these automorphisms to be trivial.

A subloop is \emph{normal} if every inner mapping preserves it, and a
loop is \emph{simple} if its only normal subloops are $\{e\}$ and the
whole loop. Since automorphicity passes to subloops and quotients,
the structure of finite automorphic loops depends first on which
simple factors can occur. Johnson, Kinyon, Nagy and Vojtěchovský
posed this problem in~\cite[Problem~1.4]{JKNV}. Kinyon conjectured
that the groups exhaust the possibilities~\cite[slide~25]{K}.

\begin{theorem}[Kinyon's conjecture]\label{thm:main}
Every finite simple automorphic loop is~a~group.
\end{theorem}

Every simple factor of a finite automorphic loop is therefore a
group. As Kinyon observed~\cite[slide~35]{K}, this suffices to recover
Lagrange's theorem even when the coset argument fails.

\begin{corollary}[Lagrange property]\label{intro:lagrange}
If $A\le B$ are subloops of a finite automorphic loop, then $|A|$
divides $|B|$.
\end{corollary}

\begin{proof}
We induct on $|B|$ as in~\cite[Theorem~1]{CKRV}. If $B$ is simple, it is a group by Theorem~\ref{thm:main}
and Lagrange's theorem applies. Otherwise take a nontrivial proper
normal subloop $N$ of $B$ and write $\pi:B\to B/N$ for the quotient map.
For $a\in A$, left multiplication by $a$ permutes $A$, and
$\pi(ax)=\pi(a)$ if and only if $x\in N$. Thus the fibre of $\pi|_A$ over
$\pi(a)$ is $a(A\cap N)$. Hence
\[
 |A|=|A\cap N|\,|\pi(A)|,\qquad |B|=|N|\,|B/N|.
\]
Both $N$ and $B/N$ are smaller automorphic loops~\cite{BP}. By induction
$|A\cap N|$ divides $|N|$ and $|\pi(A)|$ divides $|B/N|$, so $|A|$ divides $|B|$.
\end{proof}

\ifdefined\CompactProof\else\enlargethispage{1.3\baselineskip}\fi
\begingroup
\linespread{0.98}\selectfont
This answers~\cite[Problem~10.2]{KKPV}. Csörgő~\cite[Theorem~3.3]{Csorgo}
proved that $|x|$ divides $|Q|$ for every element $x$ of a finite automorphic
loop $Q$. In odd order, the Lagrange and Cauchy theorems were proved
in~\cite[Theorems~4.10 and~4.11]{KKPV}.

\subsection{Background}
Johnson, Kinyon, Nagy and Vojtěchovský excluded nonassociative examples
of order below $2500$~\cite[Theorem~1.2]{JKNV}. Vojtěchovský~\cite[Proposition~3.9]{V}
reports that Cameron and Leemans extended the search to orders below $4096$.

Kinyon, Kunen, Phillips and Vojtěchovský proved solvability in odd
order~\cite{KKPV}, and Grishkov, Kinyon and Nagy in the finite commutative
and $2$-power cases~\cite{GKN}. A nontrivial solvable simple loop is cyclic
of prime order. This leaves the noncommutative case of even order
divisible by an odd prime.

\subsection{From one translation to associativity}
Write $L_a(z)=az$ and $R_b(z)=zb$. The obstruction in the opening
paragraph is the possible failure of $R_c^2=1$ when $c^2=e$.
The equality $c^2=e$ determines the orbit of $e$ under $R_c$, but
says little by itself about the remaining orbits. We shall use
simplicity to pass from that one orbit to the whole loop.

An earlier manuscript of the author~\cite{Y} uses local descent and
the classification of finite simple groups. The present proof does not
depend on that argument. We work directly with the action of the
multiplication group $G$ on a nontrivial finite simple automorphic
loop $Q$. The equality $a(zb)=(az)b$ says that $L_a$ commutes with
$R_b$. Our first step reduces all these commutation relations to one
structural condition on $G$.

\begin{theorem}[Regularity criterion, Proposition~\ref{regular:criterion}]\label{intro:regular}
If the multiplication group of a finite simple automorphic loop contains
a regular normal subgroup, the loop is associative.
\end{theorem}

This extends the result of Kinyon, Kunen, Phillips and
Vojtěchovský~\cite[Proposition~7.3]{KKPV} from the socle of $G$ to any regular
normal subgroup. A subgroup acts \emph{regularly} if exactly one of its
elements sends any given point to any other. This identifies $Q$ with
the subgroup. Normality makes the product affine in each variable.
In the abelian case the difference of the two formulas gives a Lie
bracket, to which we apply Engel's theorem (Section~\ref{sec:regular}).

Simplicity makes $G$ primitive. Hence a nontrivial normal subgroup
$N$ of $G$ is transitive, as is its centralizer in the symmetric group
if that centralizer is nontrivial. Two commuting transitive groups
act regularly because an element of either group fixing a point fixes the
entire orbit of that point under the other. It therefore suffices to
find \emph{one} nonidentity permutation commuting with all the
generators of a suitable $N$ (Corollary~\ref{regular:centralizer}).

\subsection{The main case}
In even order the inversion map $J(x)=x^{-1}$ fixes some $c\ne e$.
When $J$ is nontrivial, we prove that multiplication by any such $c$
pairs off all the points of the loop.

\begin{theorem}[Translation squares, Theorem~\ref{squares:translations}]\label{intro:square}
Let $Q$ be a finite simple automorphic loop of even order with $J\ne1$.
If $c\in Q$ satisfies $cc=e$, then $L_c^2=R_c^2=1$.
\end{theorem}

Let $N$ be generated by the $L_c$ with $cc=e$. The stabilizer $H=G_e$
permutes these generators by conjugation, so it normalizes $N$. Since
$H$ is maximal and $N$ moves $e$, we have $NH=G$ and $N$ is normal in $G$.
Section~\ref{sec:coprime} constructs a nonidentity right translation $R_x$
of odd order such that each $[R_x,L_c]$ centralizes both factors. The order of each commutator therefore divides both $|R_x|$ and $2$, so $R_x$ centralizes $N$.

Both steps use the action of $H$. For $c\ne e$ with $cc=e$, put
\[
                    t=(L_cJL_c^{-1})J.
\]
This product of two conjugates of inversion determines $c$ uniquely. An inner mapping fixes $c$
precisely when it commutes with $t$. To prove Theorem~\ref{intro:square}
it suffices to show that every $L_b^2$ with $bb=e$ fixes~$c$.
These squares generate a normal subgroup of $H$,
so their common fixed points form a normal subloop. Once this
subloop contains $c$, simplicity makes it all of $Q$.

Section~\ref{sec:inner} finds elements $u$ of odd prime order in $H$
that $t$ inverts. Section~\ref{sec:square} uses them to prove
$[L_b^2,t]=1$. One of the same elements then supplies the multiplier
$x$ of the required right translation through the equation $cx=u(c)$.

\endgroup
\subsection{The other cases}
In odd order, $e$ is the only fixed point of $J$. This isolates $J$
among its conjugates and allows us to apply Glauberman's $Z^*$-theorem
and the Feit--Thompson theorem. When $J=1$ the loop is commutative
of exponent two. Appendix~\ref{sec:two} gives an independent argument
for this case. Readers invoking the known solvability
theorem~\cite{GKN} may omit it. Section~\ref{sec:outlook} deduces
Cauchy's theorem and discusses the Sylow existence problem.

\subsection{Methodology}
\begingroup\small
The author used GPT-6.3 Astra in Codex extensively to develop the proof
of Theorem~\ref{thm:main}, especially Theorem~\ref{intro:square} and
Section~\ref{sec:coprime}, to write the Lean~4 proofs and to draft and
revise the paper. The model had access to Visual Studio Code and Exa.
It helped review the literature, prepare the bibliography and code the
figures in TikZ. Additional GPT-6.3 Astra agents checked arguments and calculations.
Wolfram Alpha was used to check exact calculations during proof development.
The author personally verified the mathematical arguments and citations
and takes full responsibility for the mathematics, code and text.
The Lean sources are archived on
\href{https://doi.org/10.5281/zenodo.25629085}{Zenodo (DOI~\mbox{10.5281/zenodo.25629085})}.\par
\endgroup

\subsection{Formalization}
We have formalized Theorem~\ref{thm:main} in Lean~4~\cite{Lean} using
Mathlib~\cite{Mathlib}. For the Baer--Suzuki theorem, Glauberman's
$Z^*$-theorem and the Feit--Thompson theorem we use proofs adapted from
the AxiomMath development~\cite{CFSG}. Appendix~\ref{sec:lean} describes
the correspondence with the formal proof and explains how to check it.

\subsection{Guide to the proof}
\begin{figure}[H]
\centering
\ifdefined\CompactProof
  \tikzset{every picture/.style={scale=.84,transform shape}}
\fi
\begin{tikzpicture}[x=1mm,y=1mm,
 every node/.style={font=\small,align=center,inner sep=2pt},
 boxstep/.style={draw,thin,minimum height=11mm,minimum width=42mm},
 flow/.style={-{Stealth[length=1.7mm,width=1.4mm]},thin}]
\node[boxstep] (pre) at (0,0) {\S\ref{sec:base}\quad Translations\\and inversion};
\node[boxstep] (reg) at (-25,-18) {\S\ref{sec:regular}\quad Regularity criterion};
\node[boxstep] (odd) at (-50,-36) {Odd order\\Proposition~\ref{regular:odd}};
\node[boxstep] (even) at (0,-36) {\S\S\ref{sec:inner}--\ref{sec:coprime}\quad Even order, $J\ne1$\\Coprime translations};
\node[boxstep] (two) at (50,-36) {Appendix~\ref{sec:two}\quad $J=1$\\A common kernel};
\draw[flow] (pre.south) -- ++(0,-3) -| (reg.north);
\draw[flow] (pre.east) -| (two.north);
\draw[flow] (reg.south) -- ++(0,-3) -| (odd.north);
\draw[flow] (reg.south) -- ++(0,-3) -| (even.north);
\draw[thin] (-71,-48) -- (-37,-48) (37,-48) -- (71,-48);
\node at (0,-48) {\textsc{Even order with nontrivial inversion}};
\node[boxstep] (rot) at (-50,-62) {Proposition~\ref{inner:rotation}\\Odd rotations};
\node[boxstep] (shift) at (0,-62) {Lemmas~\ref{squares:shift}--\ref{squares:odd}\\Odd order and centrality};
\node[boxstep] (exchange) at (50,-62) {Proposition~\ref{squares:exchange}\\Commutator identity};
\node[boxstep] (rad) at (-50,-82) {Proposition~\ref{inner:radical}\\Trivial radical of $H$};
\node[boxstep] (group) at (0,-82) {Lemma~\ref{squares:group}\\$Y$ fixes $c$};
\node[boxstep] (sq) at (50,-82) {Theorem~\ref{squares:translations}\\$L_b^2=R_b^2=1$};
\node[boxstep] (power) at (50,-102) {Proposition~\ref{coprime:powers}\\$R_x^n=R_{x^n}$};
\node[boxstep] (cop) at (-50,-102) {Lemma~\ref{coprime:mixed}\\Coprime orders};
\node[boxstep] (end) at (0,-102) {Proposition~\ref{coprime:even}\\Associativity};
\draw[flow] (rot) -- (shift);
\draw[flow] (shift) -- (exchange);
\draw[flow] (exchange.south) -- ++(0,-4.5) -| (group.north);
\draw[flow] (rad) -- (group);
\draw[flow] (group) -- (sq);
\draw[flow] (sq) -- (power);
\draw[flow] (power) -- (end);
\draw[flow] (cop) -- (end);
\end{tikzpicture}
\caption{Main dependencies. Odd rotations control the commutators.
The trivial radical of $H$ forces $[h_b,t]=1$.}
\label{fig:proof}
\end{figure}
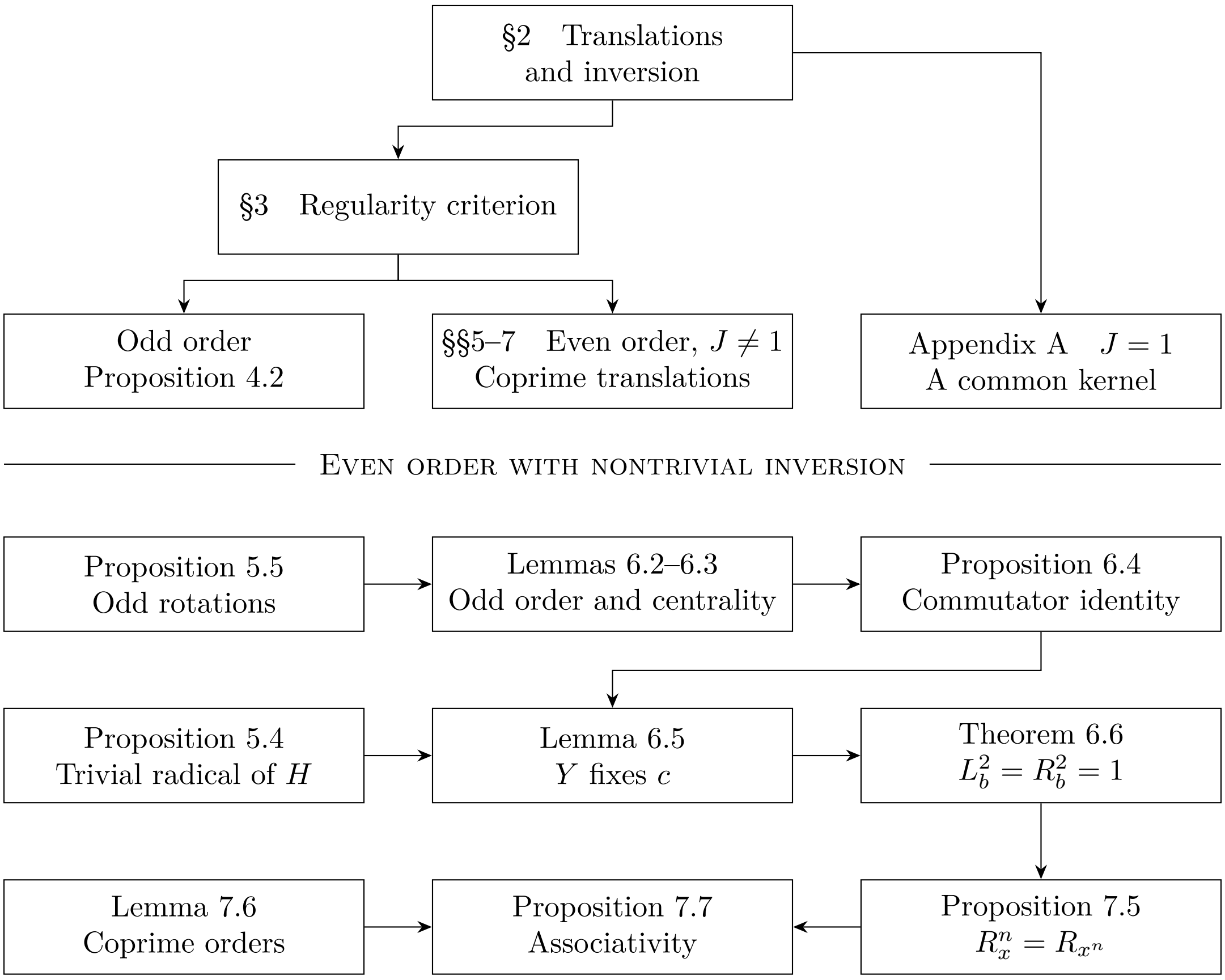

The upper part of Figure~\ref{fig:proof} separates the three cases.
The lower part follows the argument in even order with $J\ne1$.
Tables~\ref{tab:uses} and~\ref{tab:notation} record the hypotheses and
the notation used in that argument.

Reading the lower diagram from the conclusion back to its hypotheses
explains why the two translation arguments differ. For the left
translations a common fixed point of their squares suffices. For the
right translation we need an identity for its powers at every point,
and the choice of rotation that gives this identity may depend on
the point.

\section{Translations and inversion}\label{sec:base}

\subsection{Notation and primitivity}
Write $xy$ for the product in $Q$ and $e$ for the identity. The left and right translations are the permutations
\[
  L_x(y)=xy,\qquad R_x(y)=yx.
\]
We use $x\backslash y=L_x^{-1}(y)$ and $x/y=R_y^{-1}(x)$
for the two divisions. A subloop contains $e$ and is closed under
multiplication and both divisions. Put
\[
  G=\langle L_x,R_x\mid x\in Q\rangle,\qquad H=G_e.
\]
Permutations act on the left and are composed from right to left.
We write $1$ for the identity permutation. Our conventions for
conjugation and commutators in a group are
\[
  {}^g p=gpg^{-1},\qquad [g,p]=gpg^{-1}p^{-1}.
\]

\begin{lemma}[Albert]\label{base:primitive}
A loop $Q$ of order greater than one is simple if and only if its
multiplication group $G$ acts primitively on $Q$. In this case $H$ is
a maximal subgroup of $G$.
\end{lemma}

\begin{proof}
Albert~\cite[Theorem~8]{Albert} characterized simplicity by the transitivity
of every nontrivial normal subgroup of $G$. For the primitivity formulation
see~\cite[Proposition~9]{GKN}, \cite[Proposition~3.1]{JKNV}
and~\cite[Proposition~7.1]{KKPV}.
For maximality, let $H\le H_1\le G$. Equality of the cosets $L_xH_1$ and
$L_yH_1$ defines a $G$-invariant equivalence relation since
$gL_xH_1=L_{g(x)}H_1$. The class of $e$ is $H_1(e)$. If this is $\{e\}$,
then $H_1=H$. If $H_1(e)=Q$, each $g\in G$ agrees at $e$ with some $\eta\in H_1$,
so $\eta^{-1}g\in H\le H_1$ and $H_1=G$.
\end{proof}

\subsection{Where simplicity enters}
For Lemmas~\ref{base:transport}--\ref{base:labels}, $Q$ can be \emph{any} automorphic loop.
Only the injectivity and order conclusions of Lemma~\ref{base:labels}
will use simplicity. We recall the translation identities
of~\cite{JKNV,KKPV} with our conventions.

\subsection{Transport and powers}
Define $x^n=L_x^n(e)$ for $n\in\mathbb Z$. Since each $\gamma\in H$ preserves
multiplication, it preserves both divisions and satisfies
\begin{equation}\label{base:conjugation}
  {}^\gamma L_x=L_{\gamma(x)},\qquad {}^\gamma R_x=R_{\gamma(x)}.
\end{equation}

\begin{lemma}[Two-point principle]\label{base:transport}
Let $p,q\in G$ satisfy $p(e)=q(e)$. If $p(x)=q(x')$ and $p(y)=q(y')$,
then $p(xy)=q(x'y')$, and likewise for both divisions. Moreover,
$p(x^n)=q((x')^n)$ for every $n\in\mathbb Z$. In particular, elements of $G$
that agree at $e$ and $x$ agree on all powers of~$x$.
\end{lemma}

\begin{proof}
The permutation $\gamma=q^{-1}p$ belongs to $H$ and sends $x,y$ to $x',y'$.
It is an automorphism, which proves the first assertions. By
\eqref{base:conjugation}, $\gamma L_x^n=L_{x'}^n \gamma$. Apply both sides to $e$.
\end{proof}

\begin{lemma}\label{base:powers}
For any $x\in Q$, its powers form a cyclic group with
$x^m x^n=x^{m+n}$. The permutations $L_{x^i}$ and $R_{x^j}$, for all
$i,j\in\mathbb Z$, commute pairwise.
\end{lemma}

\begin{proof}
The permutation $L_x^{-1}R_x\in H$ fixes $x$ and so commutes with $L_x$.
Thus $L_xR_x=R_xL_x$, which is the flexibility identity $x(yx)=(xy)x$.
Now $L_x^m$ and $L_{x^m}$ agree at $e$ and at $x$, since
\[
  L_x^m(x)=L_x^m R_x(e)=R_x L_x^m(e)=x^m x.
\]
The two-point principle (Lemma~\ref{base:transport}) at $x^n$ gives
$x^{m+n}=x^m x^n$. This makes the powers a cyclic group, with $x^0=e$
and $(x^m)^n=x^{mn}$.

The maps $L_xR_y$ and $R_{xy}$ agree at $e,x$. Evaluating them at $x^i$
gives $x(x^iy)=x^i(xy)$. Hence $L_{x^i}R_y$ and $R_{x^iy}$ also agree
at $e,x$. Evaluating at $x^j$ gives
\[
  x^i(x^j y)=x^j(x^iy).
\]
This proves commutation of the left translations. Reversing the product
gives the right translation version, since the opposite loop has the same
$G,H$ and powers. For the mixed identity, $L_xL_y$ and $L_{xy}$ agree
at $e,x$ by flexibility. Evaluation at $x^j$ gives
$x(yx^j)=(xy)x^j$. Thus $R_{yx^j}$ and $R_{x^j}R_y$ agree at $e,x$.
Evaluating at $x^i$ yields
\begin{equation}\label{base:mixed}
  x^i(yx^j)=(x^iy)x^j. \qedhere
\end{equation}
\end{proof}

In particular the order of a loop element $x$ is well defined. We use
$|x|$ for this order and $|g|$ for the order of a permutation $g$.

\subsection{Inversion}
Write $J(x)=x^{-1}$ for the inverse in the cyclic group of powers of $x$.
In particular $J^2=1$.

\begin{lemma}[Antiautomorphic inverse property]\label{base:inverse}
For all $x,y\in Q$ we have $(xy)^{-1}=y^{-1}x^{-1}$. Consequently $J$
normalizes $G$ and centralizes $H$.
\end{lemma}

\begin{proof}
Put $a=xy$ and choose $b,d$ with $ab=x$ and $bd=a^{-1}$. The
permutations $p=L_aL_b$ and $q=L_x$ agree at $e$. Since
$p(b^{-1})=a=q(y)$, the two-point principle gives $p(b)=q(y^{-1})$.
Also $p(d)=e=q(x^{-1})$. Transporting the product $bd$ and using
\eqref{base:mixed} gives
\[
  x(y^{-1}x^{-1})=p(bd)=a(ba^{-1})=(ab)a^{-1}=x a^{-1}.
\]
Cancellation proves the assertion. In particular
\[
  {}^J L_x=R_{x^{-1}},\qquad {}^J R_x=L_{x^{-1}},
\]
so $J$ normalizes $G$. It centralizes $H$ because an automorphism
preserves inverses.
\end{proof}

If $J=1$, the product is commutative and every square is $e$. We will
treat this case separately in Appendix~\ref{sec:two}.

\subsection{Conjugates of inversion}
Although $J$ need not belong to $G$, the product of any two of its
$G$-conjugates lies in $G$. For each $x\in Q$ define
\begin{equation}\label{base:definitions}
  d_x=L_xJL_x^{-1},\qquad P_x=d_xJ=L_xR_{x^{-1}}^{-1},
  \qquad \tau_x=R_xL_x^{-1}.
\end{equation}
We call $d_x$ the label of $x$ and $P_x$ its displacement. The permutation
$\tau_x$ belongs to $H$ because $L_x$ and $R_x$ commute and agree at $e$.

\begin{lemma}\label{base:labels}
For $g\in G$ and $x\in Q$ one has $d_{g(x)}={}^g d_x$ and
$d_{J(x)}={}^Jd_x$. If $Q$ is simple and $J\ne 1$, the maps $x\mapsto d_x$ and
$x\mapsto P_x$ are injective. The following identities hold for
$x,y\in Q$, $\gamma\in H$ and $n\in\mathbb Z$.
\begin{align}
  P_e&=1,\qquad {}^J P_x=P_{x^{-1}}=P_x^{-1},\qquad
  P_{\gamma(x)}={}^\gamma P_x,\label{base:actions}\\
  P_{xy}&={}^{L_x}P_y\,P_x={}^{R_y}P_x\,P_y,\label{base:product}\\
  P_{x^n}&=P_x^n,\qquad \tau_{x^{-1}}=\tau_x^{-1}.\label{base:step-power}
\end{align}
In particular, if $Q$ is finite and simple with $J\ne1$, then $|P_x|=|x|$.
\end{lemma}

\begin{proof}
If $k\in G$ takes $e$ to $x$, then $L_x^{-1}k\in H$ commutes with $J$,
so $d_x=kJk^{-1}$. In particular $d_x=R_xJR_x^{-1}$. Using $gk$ and
$JkJ$ as representatives of $g(x)$ and $J(x)$ proves equivariance.

For simple $Q$ with $J\ne1$, injectivity of $x\mapsto d_x$ is equivalent
by equivariance to $C_G(J)=H$, proved in~\cite[Lemma~7.2]{KKPV} for
nonassociative $Q$. Indeed, equality of labels is a $G$-invariant
equivalence relation. If all labels coincide, $J$ commutes with $G$
and fixes $e$, so $J=1$ by transitivity. Lemma~\ref{base:primitive}
thus gives both injectivity assertions.

For arbitrary $Q$, \eqref{base:actions} follows from the definitions and
equivariance. For \eqref{base:product}, use $xy=L_x(y)=R_y(x)$.
For example,
\[
  P_{xy}=L_xd_yL_x^{-1}J=(L_xP_yL_x^{-1})P_x.
\]
By Lemma~\ref{base:powers}, $[L_x,P_x]=1$. The recurrence
$P_{x^{n+1}}={}^{L_x}P_{x^n}P_x$ thus gives $P_{x^n}=P_x^n$ by induction
in both directions from $n=0$. Finally $\,{}^J\tau_x=\tau_{x^{-1}}^{-1}$
by Lemma~\ref{base:inverse}, and $\tau_x\in H$ is centralized by $J$.
For $Q$ simple with $J\ne1$, injectivity gives $P_x^n=1$ precisely when $x^n=e$.
\end{proof}

\begin{example}\label{base:A5}
In a group, $P_x$ sends $y$ to $xyx$. For an involution $c$ this is
conjugation by $c$. Take $c=(12)(34)$ and $b=(12)(35)$ in $A_5$. Their
product is $bc=(345)$. Since $A_5$ has trivial center, conjugation by
$bc$, namely $P_bP_c$, has order three.

More generally, if $b^2=c^2=e$ in our loop, then $P_b^2=P_c^2=1$,
so $P_c$ inverts $P_bP_c$. The order of $P_bP_c$ depends on the pair.
For finite simple $Q$ of even order with $J\ne1$, Proposition~\ref{inner:rotation} will give,
for each such $c\ne e$, a choice of $b$ for which $P_bP_c$ has
odd prime order.
\end{example}

\begin{example}[A nontrivial commutator on six points]\label{base:dihedral}
Write $A_r=(0,r)$ and $B_r=(1,r)$ in $\mathbb Z_2\times\mathbb Z_n$.
For $m^2=1$ in $\mathbb Z_n$ consider the dihedral construction
of~\cite{KKPV},
\[
 (i,r)(j,s)=\bigl(i+j,\,m^{ij}((-1)^j r+s)\bigr).
\]
Here $i,j$ are represented by $0,1$. Equivalently,
\[
 A_rA_s=A_{r+s},\quad A_rB_s=B_{s-r},\quad
 B_rA_s=B_{r+s},\quad B_rB_s=A_{m(s-r)}.
\]
The identity is $A_0$, and each translation is bijective since $m$
is a unit. The first projection has kernel $\{A_r\}$, so the loop
is nonsimple for $n>1$. Inversion negates the index in the $A$ row
and fixes the $B$ row pointwise.

To see automorphicity directly, consider the two slopes of a translation
on the row indices. A translation preserving the rows has the same
slope on both. One exchanging them has slopes $d,md$ on the $A,B$
rows, respectively. These two forms are closed under composition,
since composing two row exchanges gives the same slope on both rows.
They are also closed under inversion. Hence an element of $G$ fixing
$A_0$ has the form
\[
              F_{d,q}(A_r)=A_{dr},\qquad
              F_{d,q}(B_r)=B_{dr+q}.
\]
This map preserves the four product rules. In particular, the two
copies of $q$ cancel in $B_{dr+q}B_{ds+q}=A_{md(s-r)}$.

Set $b=B_1$, $c=B_0$ and abbreviate $h_b=L_b^2$, $t=P_c$.
Both $b$ and $c$ square to $e$. Multiplying twice on the left by $b$
and using $P_{B_s}R_{B_s}=L_{B_s}$ gives
\[
 h_b=F_{m,1-m},\qquad P_{B_s}=F_{-1,2s},\qquad t=F_{-1,0}.
\]
Thus $h_bth_b^{-1}$ acts on the $B$ row by $r\mapsto 2(1-m)-r$.
Composing with $t^{-1}=t$ gives
\[
                         [h_b,t]=F_{1,2(1-m)}.
\]
Now take $n=3$ and $m=2$. We have $h_b(c)=B_2\ne c$, and
\[
                   [h_b,t]=(B_0\ B_1\ B_2)
\]
fixes every $A_r$. In particular this commutator detects a failure
of associativity at $c$. Six is the smallest possible order of a
nonassociative automorphic loop~\cite[Introduction, table of $Q_6$]{V}.
The entries $1,\ldots,6$ in Vojtěchovský's table correspond here to
$A_0,B_0,B_1,A_2,A_1,B_2$, respectively.

The overlapping cosets in the introduction now follow from the four
product rules. For $S=\{A_0,B_0\}$,
\[
             A_1 S=\{A_1,B_2\},\qquad B_2 S=\{B_2,A_2\}.
\]
\end{example}

\section{Regular normal subgroups}\label{sec:regular}

Unless stated otherwise, $Q$ is a nontrivial finite simple automorphic
loop from now through Section~\ref{sec:coprime}.
We show that the presence of a regular normal subgroup $N$ of $G$ forces
$Q$ to be associative. Regularity gives the points of $Q$ a second
multiplication, the group law of $N$. Normality makes both left and right
loop translations affine for this law. If $N$ is nonabelian, comparing
the two affine identities determines the loop product up to reversal.
For abelian $N$ the difference gives a Lie bracket, as in the Lie
ring correspondence in~\cite{KKPV} and the affine case in~\cite{GKN}.
Kinyon, Kunen, Phillips and Vojtěchovský~\cite[Proposition~7.3]{KKPV}
had already excluded a regular socle in a nonassociative example.
Here $N$ can be any regular normal subgroup.

\subsection{Regular coordinates}

Let $N\trianglelefteq G$ act regularly on $Q$, that is, transitively
with trivial point stabilizers. Thus
$\theta\colon N\to Q$, $a\mapsto a(e)$, is a bijection. In these
coordinates $e$ becomes $1$ and each $n\in N$ acts by left multiplication,
since $n(\theta(a))=\theta(na)$. Write
\[
  f(a,b)=\theta^{-1}\bigl(\theta(a)\theta(b)\bigr)
\]
for the loop law on $N$ and reserve juxtaposition in $N$ for its group law.

For $g\in G$ let $\widetilde g=\theta^{-1}g\theta$ be its action on the
coordinates and let $\chi_g(a)=gag^{-1}$ be its conjugation action on
$N$. The identity $g(a(e))=(gag^{-1})(g(e))$ gives
$\widetilde g(a)=\chi_g(a)\widetilde g(1)$. Since $\chi_g$ is a group
automorphism,
\[
  \widetilde g(ab)=\chi_g(a)\chi_g(b)\widetilde g(1)
    =\widetilde g(a)\widetilde g(1)^{-1}\widetilde g(b).
\]
Applying this formula to $L_{\theta(a)}$ and $R_{\theta(u)}$ gives
\begin{equation}
\begin{aligned}
f(a,uv)&=f(a,u)a^{-1}f(a,v),\\
f(ab,u)&=f(a,u)u^{-1}f(b,u).
\end{aligned}
\label{form:R1}
\end{equation}

\subsection{The nonabelian case}

\begin{lemma}\label{regular:nonabelian}
If $N$ is nonabelian, then either $f(a,b)=ab$ for all $a,b\in N$ or
$f(a,b)=ba$ for all $a,b\in N$.
\end{lemma}

\begin{proof}
To compare $f$ with multiplication in $N$ and its opposite, put
\[
  \delta_+(a,v)=a^{-1}f(a,v)v^{-1},\qquad
  \delta_-(u,b)=u^{-1}f(b,u)b^{-1}.
\]
Expanding $f(ab,uv)$ by \eqref{form:R1} in the first variable and then
in the second gives
\[
\begin{aligned}
  f(ab,uv)&=f(a,uv)v^{-1}u^{-1}f(b,uv)\\
          &=f(a,u)\delta_+(a,v)\delta_-(u,b)f(b,v).
\end{aligned}
\]
Expanding the second variable first gives
\[
\begin{aligned}
  f(ab,uv)&=f(ab,u)b^{-1}a^{-1}f(ab,v)\\
          &=f(a,u)\delta_-(u,b)\delta_+(a,v)f(b,v).
\end{aligned}
\]
Canceling the outer factors gives $[\delta_+(a,v),\delta_-(u,b)]=1$.
Thus the subgroups $N_+,N_-$ generated by the respective values commute.

Both are normal in $N$. For $N_+$, the first identity of \eqref{form:R1} gives
\[
  \delta_+(a,y)^{-1}\delta_+(a,yv)
  = y f(a,y)^{-1}f(a,yv)v^{-1}y^{-1}
  = y \delta_+(a,v)y^{-1}.
\]
For $N_-$ apply the same calculation to the opposite law $(u,b)\mapsto f(b,u)$,
which satisfies the first identity of \eqref{form:R1} by the second.

Let $\pi_+\colon N\to N/N_+$ and $\pi_-\colon N\to N/N_-$ be the quotient maps.
The definitions give
\[
  \pi_+(f(a,b))=\pi_+(a)\pi_+(b),\qquad
  \pi_-(f(a,b))=\pi_-(b)\pi_-(a).
\]
By cancellation in either quotient, two points have equal images
if and only if their translates do. Equality of images is therefore
$G$-invariant. By Lemma~\ref{base:primitive} each map is injective or
constant, so each of $N_+,N_-$ is trivial or all of $N$.

If $N_+=N_-=N$, their mutual commutation makes $N$ abelian. Thus $N_+=1$,
giving $f(a,b)=ab$, or $N_-=1$, giving $f(a,b)=ba$.
\end{proof}

\subsection{The abelian case}

Suppose now that $N$ is abelian. Multiplication in $N$ and its opposite
coincide, so we use the automorphic hypothesis to extract further
information from \eqref{form:R1}. Write the law of $N$ additively,
identify $e$ with $0$ and put
\[
  x*y=f(x,y)=x+y+b(x,y).
\]
Equation \eqref{form:R1} says that $b$ is additive in each variable.
We identify each $g\in G$ with $\widetilde g$ in these coordinates.
The formula for $\widetilde g$ shows that every $\gamma\in H=G_0$ is additive.
Since $\gamma$ also preserves the loop law, it preserves $b$.

For $x\in N$ the additive translation by $-x$ belongs to $N\le G$.
Composing it after $L_x$ or $R_x$ gives, respectively,
\[
  \ell_x(y)=y+b(x,y),\qquad r_x(y)=y+b(y,x).
\]
Both fix $0$ and therefore belong to $H$. In particular they are additive
bijections preserving $b$.

\begin{lemma}\label{regular:bracket}
The operation $[x,y]=b(x,y)$ makes the additive group $N$ a Lie ring.
Its only ideals are $0$ and $N$, and the image of each adjoint operator
is abelian.
\end{lemma}

\begin{proof}
First consider an additive subgroup $I$ satisfying $b(I,N)\subseteq I$
and $b(N,I)\subseteq I$. For $u-v\in I$ we have
\[
\begin{aligned}
  (x*u)-(x*v)&=(u-v)+b(x,u-v)\in I,\\
  (u*x)-(v*x)&=(u-v)+b(u-v,x)\in I.
\end{aligned}
\]
The inverses of the translations also preserve equality modulo $I$ since each
is a power of the corresponding permutation of a finite set. This equivalence
relation is therefore $G$-invariant. Its class at $0$ is $I$, so
Lemma~\ref{base:primitive} gives $I=0$ or $I=N$.

To prove alternation, we show that $b(x,x)$ annihilates $N$ on both
sides. Expanding flexibility $x*(y*x)=(x*y)*x$ and canceling gives
\begin{equation}
b(x,b(y,x))=b(b(x,y),x).
\label{form:R2}
\end{equation}
Preservation of $b$ by $\ell_x$ gives
\[
\begin{aligned}
 b(y,x)+b(b(x,y),x)+b(\ell_x y,b(x,x))
   &=b(\ell_x y,\ell_x x)\\
   &=\ell_x b(y,x)=b(y,x)+b(x,b(y,x)).
\end{aligned}
\]
By \eqref{form:R2} the term $b(\ell_x y,b(x,x))$ vanishes. Similarly,
preservation by $r_x$ gives
\[
\begin{aligned}
 b(x,y)+b(x,b(y,x))+b(b(x,x),r_x y)
   &=b(r_x x,r_x y)\\
   &=r_x b(x,y)=b(x,y)+b(b(x,y),x).
\end{aligned}
\]
Again \eqref{form:R2} cancels the first two terms against the right side.
Since $\ell_x$ and $r_x$ are surjective, $b(z,b(x,x))=b(b(x,x),z)=0$
for every $z$.

The two-sided annihilator is an additive subgroup satisfying the two
inclusions above. If it is all of $N$, then $b=0$. If it is zero, each
$b(x,x)$ is zero since it lies in the annihilator. In either case,
expanding $b(x+y,x+y)=0$ gives $b(x,y)=-b(y,x)$.

We now use bracket notation. Expanding
$\ell_x[y,z]=[\ell_x y,\ell_x z]$ gives
\begin{equation}
[x,[y,z]]=[[x,y],z]+[y,[x,z]]+[[x,y],[x,z]].
\label{form:R3}
\end{equation}
Only the last term contains $x$ twice. Replacing $x$ by $x+v$ and subtracting
the two equations at $x$ and at $v$ gives
\[
  [[x,y],[v,z]]+[[v,y],[x,z]]=0.
\]
Set $y=x$. The first term vanishes because $[x,x]=0$, leaving
$[[v,x],[x,z]]=0$. Renaming $v$ as $y$ and using skew symmetry gives
\begin{equation}
  [[x,y],[x,z]]=0 \qquad\text{for all }x,y,z.
\label{form:R4}
\end{equation}
Thus \eqref{form:R3} becomes the derivation form of the Jacobi identity.
This proves the Lie ring axioms without division by two. The argument
for $I$ applies to every Lie ideal, and \eqref{form:R4} says that the
image of each adjoint operator is abelian.
\end{proof}

\subsection{Proof of the regularity criterion (Theorem~\ref{intro:regular})}

\begin{proposition}\label{regular:criterion}
If the multiplication group of a finite simple automorphic loop $Q$
contains a regular normal subgroup, then $Q$ is associative.
\end{proposition}

\begin{proof}
Let $N$ be such a subgroup. If $N$ is nonabelian, both laws in
Lemma~\ref{regular:nonabelian} are associative. Suppose that $N$ is
abelian and use the Lie bracket of Lemma~\ref{regular:bracket}.
It suffices to show that the bracket vanishes, for then $x*y=x+y$.

Assume to the contrary that the bracket is nonzero. Every abelian ideal
is then zero, since a nonzero ideal would be all of $N$. Fix $x\in N$
and put $T=\operatorname{ad}(x)$, so $Ta=[x,a]$. The image of $T$ is
abelian. We will show that the image of a sufficiently high power of
$T$ is also an ideal, and hence that $T$ is nilpotent.

For $m\ge0$ the derivation identity gives
\[
  T[T^{m+1}a,y]=[T^{m+2}a,y]+[T^{m+1}a,Ty]=[T^{m+2}a,y],
\]
where the second term vanishes by \eqref{form:R4}. Induction yields
\[
  [T^{m+1}a,y]=T^m[Ta,y].
\]
Since $N$ is finite, two positive powers of $T$ coincide, say
$T^n=T^{n+k+1}$ with $n\ge1$ and $k\ge0$. Then $I=T^n(N)$ is contained
in $T(N)$ and is abelian. To check that $I$ is an ideal, use the equality
of powers to compute, for every $y\in N$,
\[
  [T^n a,y]=[T^{n+k+1}a,y]=T^{n+k}[Ta,y]=T^n\bigl(T^k[Ta,y]\bigr)\in I.
\]
By skew symmetry this proves that $I$ is an ideal. Hence $I=0$, so $T$ is
nilpotent. This holds for every adjoint operator.

To apply Engel's theorem over a field, choose a prime $p\mid |N|$.
Multiplication by $p$ on $N$ has nonzero kernel by Cauchy's theorem,
so its image $pN$ is proper. Biadditivity makes $pN$ an ideal, hence
$pN=0$. Thus $N$ is a finite-dimensional vector space over $\mathbb F_p$
and the bracket is $\mathbb F_p$-bilinear. Since every adjoint operator
is nilpotent, Engel's theorem~\cite[\S\S3.2--3.3]{Humphreys} implies that
this Lie algebra is nilpotent. The last nonzero term of its lower central
series lies in the center, giving a nonzero abelian ideal. This
contradiction proves the proposition.
\end{proof}

The formal proof uses the version of Engel's theorem in Mathlib over
$\mathbb Z$. Its hypothesis that the underlying module be Noetherian
holds by finiteness.

The next consequence will be used in two different ways. In odd order
we will construct a nontrivial solvable normal subgroup of $G$. In even
order with $J\ne1$ we will find a nontrivial normal subgroup with a
nontrivial centralizer.

\begin{corollary}\label{regular:centralizer}
Suppose $Q$ is nonassociative. For every $1\ne N\trianglelefteq G$ we have
$C_{\operatorname{Sym}(Q)}(N)=1$, and $N$ is not solvable.
\end{corollary}

\begin{proof}
Every nontrivial subgroup of $\operatorname{Sym}(Q)$ normalized by $G$
is transitive. Indeed, its orbits form a $G$-invariant partition and
at least one orbit contains two points. Lemma~\ref{base:primitive}
therefore forces a single orbit.

Both $N$ and its centralizer $C=C_{\operatorname{Sym}(Q)}(N)$ are
normalized by $G$. If $C\ne1$, both groups are transitive. Any element
of $N$ fixing $e$ then fixes the entire $C$-orbit of $e$ and is the
identity. This makes $N$ regular, contrary to
Proposition~\ref{regular:criterion}.

In particular $G$ has no nontrivial abelian normal subgroup, since
such a subgroup would centralize itself. If $N$ were solvable, the
last nontrivial term of its derived series would be abelian,
characteristic in $N$ and hence normal in $G$, a contradiction.
\end{proof}

\section{Inversion in odd and even order}\label{sec:odd}

The fixed points of inversion separate the two cases. In odd order
we use the unique fixed point to apply Glauberman's $Z^*$-theorem.
In even order each additional fixed point gives a displacement of
square one. Lemmas~\ref{tools:baer}--\ref{tools:group} prepare the group
arguments we shall apply to these displacements when $J\ne1$.

\begin{lemma}\label{regular:parity}
For any finite automorphic loop $Q$, its order is even if and only if $J$ fixes some $a\ne e$,
or equivalently, if and only if some $a\ne e$ satisfies $a^2=e$.
\end{lemma}

\begin{proof}
We recall the argument of~\cite[Lemma~4.6(ii) and Corollary~4.8]{KKPV}.
If $|Q|$ is even, $J$ fixes an even number of points since its other orbits
have size two. Besides $e$ it therefore fixes some $a\ne e$, so $a^2=e$.

Conversely, suppose $a\ne e$ and $a^2=e$. The pairs $(x,y)$ with
$xy=a$ are in bijection with $Q$ via the first coordinate. The map
\[
  (x,y)\longmapsto (y^{-1},x^{-1})
\]
preserves this set because $y^{-1}x^{-1}=(xy)^{-1}=a$. It is an
involution without fixed points, since a fixed pair would give $xy=e$.
Hence $|Q|$ is even.
\end{proof}

\begin{proposition}[Odd order]\label{regular:odd}
A finite simple automorphic loop of odd order is~a~group.
\end{proposition}

\begin{proof}
The one-element case is immediate, so assume $|Q|>1$.
By Lemma~\ref{regular:parity}, $e$ is the unique fixed point of $J$.
Hence $J$ has order two. By
Lemma~\ref{base:labels} both the labels $d_x$ and the displacements
$P_x$ are injective functions of $x$.

Put $\Gamma=\langle G,J\rangle\le\operatorname{Sym}(Q)$. The identity
$d_{g(x)}={}^g d_x$ holds for $g\in G$ and for $g=J$ by
Lemma~\ref{base:labels}. It is preserved by composition, hence holds
throughout $\Gamma$. In particular, every conjugate of $J=d_e$ in
$\Gamma$ has the form $gJg^{-1}=d_{g(e)}$.
If it commutes with $J$, then
\[
  d_{J(g(e))}=Jd_{g(e)}J^{-1}=d_{g(e)}.
\]
Injectivity gives $J(g(e))=g(e)$, so $g(e)=e$. Thus $J$ is the only
conjugate of $J$ in $\Gamma$ that commutes with $J$.

To verify the Sylow hypothesis of the $Z^*$-theorem, take a Sylow
$2$-subgroup $T_2$ of $\Gamma$ containing $J$. On the $T_2$-conjugacy class of
$J$, conjugation by $J$ has just one fixed point. The class therefore
has odd size, and its size is also a power of two. Hence the class is
a singleton and $J\in Z(T_2)$. Every $\Gamma$-conjugate of $J$ lying in $T_2$
now commutes with $J$, so $J$ is the only such conjugate.
In other words, $J$ is weakly closed in $T_2$ with respect to $\Gamma$.

Glauberman's $Z^*$-theorem~\cite{Glauberman} gives a normal subgroup
$N$ of odd order in $\Gamma$ such that $JN$ is central in $\Gamma/N$. Thus
\[
  gJg^{-1}J^{-1}\in N\qquad(g\in \Gamma).
\]
Taking $g=L_x$ shows that every displacement
$P_x=d_xJ=L_xR_{x^{-1}}^{-1}$ lies in $N\cap G$. Since $P_e=1$ and
$x\mapsto P_x$ is injective, this intersection is nontrivial. It is
normal in $G$ and has odd order, so it is solvable by the
Feit--Thompson theorem~\cite{FT}. Corollary~\ref{regular:centralizer}
now implies that $Q$ is associative and hence a group.
\end{proof}

The formal proofs of the two finite group theorems used here come
from~\cite{CFSG} and are identified in Appendix~\ref{sec:lean}.

In even order, Lemma~\ref{regular:parity} gives $c\ne e$ with
$c=c^{-1}$. If $J\ne1$, injectivity gives $1\ne P_c=L_cR_c^{-1}$,
so the loop is noncommutative. Sections~\ref{sec:inner}--\ref{sec:coprime}
treat this case. Appendix~\ref{sec:two} handles $J=1$ separately.

\subsection{Group-theoretic tools for the even case}
\label{sec:tools}
We isolate three group arguments. The first produces rotations, the
second excludes abelian normal subgroups of the inner mapping group
and the third controls the subgroup generated by translation squares.
The letters in these lemmas refer to abstract groups. As in
Section~\ref{sec:base}, maps compose from right to left,
$\,{}^g p=gpg^{-1}$ and $[g,p]=gpg^{-1}p^{-1}$.

\begin{lemma}[An element inverted by an involution]\label{tools:baer}
If $H$ is finite and has no nontrivial normal $2$-subgroup, each
involution $t\in H$ inverts an element of odd prime order in $H$.
\end{lemma}

\begin{proof}
For $g\in H$ put $v=t({}^g t)$. Since
$\,{}^t v=v^{-1}$, the subgroup $\langle v\rangle$ is normal of index at
most two in $\langle t,{}^g t\rangle=\langle t,v\rangle$. If $v$ had
$2$-power order for every $g\in H$, then every pair $t,{}^g t$ would
generate a $2$-group. By the Baer--Suzuki theorem~\cite{AL,Baer}, applied
in the finite group $H$, this would put $t$ in a normal $2$-subgroup of
$H$, contrary to hypothesis. Thus for some $g$ the order
$|v|$ has an odd prime divisor $p$. The element $v^{|v|/p}$ has order $p$
and is inverted by $t$.
\end{proof}

We will use the next lemma in Proposition~\ref{inner:radical} to
rule out an abelian normal subgroup of $H$. It lets us pass from
commutation at matching inputs to commutation of the two images, and
then to triviality of the second image. All conjugations take place
in $\Omega$, with no restriction on the order of $\kappa$.

\begin{lemma}[Two homomorphisms]\label{tools:paired}
Let $\kappa$ be an element of a group $\Omega$ and let $K\le\Omega$.
Let $\mathcal A$ be an abelian group in which every element is a square, and let
$\varphi,\psi\colon \mathcal A\to K$ be homomorphisms. Write $\varphi_i=\varphi(i)$
and $\psi_i=\psi(i)$. Suppose that for all $i\in \mathcal A$,
\[
 [\varphi_i,\psi_i]=1,\qquad {}^{\kappa} \varphi_i=\varphi_i,\qquad {}^{\kappa} \psi_i=\psi_i^{-1}.
\]
If every element of $C_K(\varphi(\mathcal A))$ inverted by $\kappa$ has square one, then
$\psi(\mathcal A)=1$.
\end{lemma}

\begin{proof}
Put $Z(i,j)=[\varphi_i,\psi_j]=
\varphi_i\psi_j\varphi_i^{-1}\psi_j^{-1}$. We show that $Z(i,j)$ belongs to
$C_K(\varphi(\mathcal A))$ and is inverted by $\kappa$. This will let us apply the
centralizer hypothesis first to the commutators and then to $\psi(\mathcal A)$.

The relation $[\varphi_{i^{-1}j},\psi_{i^{-1}j}]=1$ expands to
\[
 \varphi_i^{-1}\varphi_j \psi_i^{-1}\psi_j=\psi_i^{-1}\psi_j \varphi_i^{-1}\varphi_j .
\]
Multiplying on the left by $\psi_i \varphi_i$ and on the right by $\varphi_j^{-1}\psi_j^{-1}$
and using $[\varphi_i,\psi_i]=[\varphi_j,\psi_j]=1$ gives
\begin{equation*}
 Z(i,j)=[\varphi_i,\psi_j]=[\psi_i,\varphi_j].
 \tag{$*$}\label{tools:exchange}
\end{equation*}
Now $\psi_j$ commutes with $\psi_i$ since $\psi(\mathcal A)$ is abelian, and with $\varphi_j$
by hypothesis. Thus \eqref{tools:exchange} shows that $\psi_j$ commutes with
$Z=Z(i,j)$. It follows that
\[
 {}^{\kappa} Z=[\varphi_i,\psi_j^{-1}]=\psi_j^{-1}Z^{-1}\psi_j=Z^{-1}.
\]

For $\ell\in \mathcal A$, apply \eqref{tools:exchange} at $\ell i,j$. Expanding the two
commutators by $[xy,z]={}^x[y,z]\,[x,z]$ gives
\[
 ({}^{\varphi_\ell}Z)\,Z(\ell,j)=[\varphi_\ell \varphi_i,\psi_j]=[\psi_\ell \psi_i,\varphi_j]=({}^{\psi_\ell}Z)\,Z(\ell,j).
\]
Canceling the right factor gives $\,{}^{\varphi_\ell}Z={}^{\psi_\ell}Z$. Conjugating
this equality by $\kappa$ and taking inverses gives
$\,{}^{\varphi_\ell}Z={}^{\psi_\ell^{-1}}Z$. Since $\varphi_\ell$ and $\psi_\ell$ commute,
\[
 {}^{\varphi_\ell^2}Z
 ={}^{\varphi_\ell}({}^{\psi_\ell}Z)
 ={}^{\psi_\ell}({}^{\varphi_\ell}Z)
 ={}^{\psi_\ell}({}^{\psi_\ell^{-1}}Z)=Z .
\]
Every element of $\varphi(\mathcal A)$ is some $\varphi_\ell^2$, so $Z$ centralizes $\varphi(\mathcal A)$.
As $Z\in K$ and $\kappa$ inverts $Z$, our hypothesis gives $Z(i,j)^2=1$
for all $i,j$.

Choose $m\in \mathcal A$ with $m^2=j$. Since $\psi_m$ centralizes $Z(i,m)$,
\[
 Z(i,j)=[\varphi_i,\psi_m^2]=Z(i,m)\,({}^{\psi_m}Z(i,m))=Z(i,m)^2=1 .
\]
Thus $\psi(\mathcal A)\le C_K(\varphi(\mathcal A))$. The same hypothesis now gives $\psi_j^2=1$
for every $j$, since $\kappa$ inverts each $\psi_j$. Again taking $m^2=j$
gives $\psi_j=\psi_m^2=1$.
\end{proof}

The next lemma turns a condition on individual commutators into a
conclusion about a whole normal subgroup. Although $I_t$ need not be a
subgroup, its elements commuting with all of $I_t$ form an abelian
subgroup $Z_t$. We will show that $Y$ normalizes $Z_t$. This allows
us to use the solvable radical of $Y$ to control $Y\cap Z_t$ without
assuming normality of $Z_t$ in $H$.

\begin{lemma}[Centralizing a normal subgroup]\label{tools:group}
Let $H$ be a finite group with no nontrivial abelian normal subgroup.
Suppose $\Sigma\subseteq H$ generates a normal subgroup $Y$ of $H$. For
$t\in H$ put
\[
  I_t=\{u\in H\mid tut^{-1}=u^{-1},\ |u|\text{ odd}\},\qquad
  Z_t=I_t\cap C_H(I_t).
\]
If $[g,t]\in Z_t$ for every $g\in \Sigma$, then $Y\le C_H(t)$.
\end{lemma}

\begin{proof}
The elements of $Z_t$ commute pairwise by definition.
Their products and inverses still have odd order,
are inverted by $t$ and centralize $I_t$. Thus $Z_t$ is an abelian
subgroup. It is normalized by $C_H(t)$, which permutes $I_t$.

To see why $Y$ also normalizes $Z_t$, take $g\in \Sigma$ and put
$v=[g,t]=gtg^{-1}t^{-1}\in Z_t$. There is a square root $m=v^{(|v|+1)/2}$ in
$\langle v\rangle$. Since $t$ inverts $m$, we have
\[
  [m^{-1}g,t]=m^{-1}[g,t]\,(tmt^{-1})=m^{-1}m^2m^{-1}=1.
\]
Hence $g\in Z_t C_H(t)\le N_H(Z_t)$. This holds for every generator.

It follows that $Y\cap Z_t$ is abelian and normal in $Y$. It lies in
the solvable radical of $Y$, the largest solvable normal subgroup of
$Y$. This radical is characteristic in $Y$ and hence normal in $H$.
If nontrivial, its last nontrivial derived subgroup would be abelian
and normal in $H$. Thus $Y\cap Z_t=1$. Every $[g,t]$ with $g\in \Sigma$
belongs to this intersection by normality of $Y$ and the hypothesis.
Consequently $Y$ centralizes $t$.
\end{proof}

\section{The inner mapping group}\label{sec:inner}

Throughout Sections~\ref{sec:inner}--\ref{sec:coprime}, $|Q|$ is even
and $J\ne1$. Call $c$ a \emph{loop involution} if $cc=e$, allowing $c=e$.
For each loop involution $b$, the square $h_b=L_b^2$ fixes $b$. Our task is to
find a single $c\ne e$ fixed by \emph{all} the squares. Since they
generate a normal subgroup of $H$, this will force every square to
be trivial (Lemma~\ref{inner:fixed}).

Fix a loop involution $c\ne e$ by Lemma~\ref{regular:parity} and put
$t=P_c$. An element of $H$ fixes $c$ precisely when it commutes with
$t$. We shall use two properties of $H$ to prove this commutation for
the squares. Its solvable radical is trivial, and $t$ inverts elements
of odd prime order. The second property will also furnish the right
translation used in Section~\ref{sec:coprime}.

As in Lemma~\ref{tools:group}, put
\[
 I_t=\{u\in H\mid {}^t u=u^{-1},\ |u|\text{ odd}\}.
\]
We call the elements of $I_t$ \emph{odd rotations} at $c$. They include
the identity. The name comes from the dihedral group generated by $t$
and any nonidentity $u\in I_t$.

\begin{table}[H]
\centering\small
\caption{Where the hypotheses enter the even case.}
\label{tab:uses}
\par\medskip
\renewcommand{\arraystretch}{1.18}
\begin{tabular}{@{}l>{\raggedright\arraybackslash}p{.75\linewidth}@{}}
\toprule
Hypothesis & What it gives\\
\midrule
Simplicity & Primitivity (Lemma~\ref{base:primitive}) and the fixed subloop argument
(Lemma~\ref{inner:fixed}). With $J\ne1$, it also gives injectivity of $x\mapsto P_x$
(Lemma~\ref{base:labels}).\\
$J\ne1$ & The labels cannot all coincide. If $J=1$ every displacement
is trivial and Appendix~\ref{sec:two} applies.\\
Even order & A nonidentity loop involution (Lemma~\ref{regular:parity}) and
the parity argument excluding normal $2$-subgroups in $H$ (Lemma~\ref{inner:fixed}).\\
Finiteness & Repetition of powers of $T$ in Proposition~\ref{regular:criterion},
Baer--Suzuki in Lemma~\ref{tools:baer} and the count of rotations in
Lemma~\ref{squares:odd}. Element orders enter both the extraction of odd-order
square roots (Lemmas~\ref{tools:group} and~\ref{coprime:product}) and the
divisibility argument in Lemma~\ref{coprime:mixed}.\\
\bottomrule
\end{tabular}
\end{table}

\begin{table}[H]
\pdfbookmark[2]{Notation for Sections 5 to 7}{notation}
\caption{Notation shared by Sections~\ref{sec:inner}--\ref{sec:coprime}.
Here $cc=bb=e$ and~$a=z/c$.}
\label{tab:notation}
\par\medskip
\centering\small
\ifdefined\CompactProof\footnotesize\setlength{\tabcolsep}{3pt}\fi
\renewcommand{\arraystretch}{1.16}
\begin{tabular}{@{}lll@{}}
\toprule
Symbol & Formula & Interpretation\\
\midrule
$G,\ H$ & $\langle L_x,R_x\mid x\in Q\rangle,\ G_e$ & Multiplication and inner mapping groups\\
$J,\ d_x$ & $J(x)=x^{-1},\ d_x=L_xJL_x^{-1}$ & Inversion and the label of $x$\\
$P_x,\ \tau_x$ & $d_xJ,\ R_xL_x^{-1}$ & Displacement and inner mapping at $x$\\
\midrule
$t$ & $P_c=L_cR_c^{-1}$ & Displacement at $c$\\
$h_b,\ Y$ & $L_b^2,\ \langle h_b\mid b^2=e\rangle$ & Translation squares and their subgroup\\
$I_t$ & $\{u\in H\mid {}^t u=u^{-1},\ |u|\text{ odd}\}$ & Odd rotations at $c$\\
$Z_t$ & $I_t\cap C_H(I_t)$ & Rotations commuting with all of $I_t$\\
$u,\ X$ & $P_b t,\ L_c uL_c^{-1}=P_{cb}$ & A product and its conjugate, $b^2=e$\\
$s$ & $R_{u(c)}R_c^{-1}=uX$ & Carries $zc$ to $z\,u(c)$ for every $z$\\
$x_u$ & $c\backslash u(c)$ & Right factor taking $c$ to $u(c)$\\
\midrule
$\alpha_z$ & $L_z^{-1}L_aL_c$ & Changes parentheses in $(ac)x$\\
$k_z$ & $t\alpha_z^{-1}t\alpha_z$ & Compares $t$ with its conjugate by $\alpha_z^{-1}$\\
\bottomrule
\end{tabular}
\end{table}

\subsection{The rotations in \texorpdfstring{$A_5$}{A5}}
Return to $c=(12)(34)$, $b=(12)(35)$ and $r=bc=(345)$ in
Example~\ref{base:A5}. Write $\iota_a(y)=aya^{-1}$. Here $h_c=L_c^2=L_{c^2}=1$ and
$t=P_c=\iota_c$. Since $A_5$ has trivial center, $a\mapsto\iota_a$
identifies $A_5$ with $H$. Thus the odd rotations at $c$ are precisely
the $\iota_a$ for which $|a|$ is odd and $cac=a^{-1}$. In particular
$crc=r^{-1}$, so $u=P_b t=\iota_r$ is a rotation of order three.

The purpose of pairing $u$ with its conjugate $X$ becomes visible
on multiplying the two permutations. Indeed,
\[
  u(y)=ryr^{-1},\qquad X(y)=c\,u(cy)=r^{-1}yr^{-1},\qquad
  s(y)=uX(y)=yr^{-2}=yr.
\]
The left factors cancel, leaving a right translation. Its multiplier is
$x_u=c^{-1}u(c)=r^{-2}=r$. Thus $z\backslash s(z)=x_u$ for every $z$.
In a loop we shall compare $z\backslash s(z)$ with $x_u$ by keeping
track of a single change of parentheses at $z$.

\subsection{Common fixed points}
In Example~\ref{base:dihedral} with $n=3$, the three powers of
$[h_b,t]$ fix the entire $A$ row. They form a normal subgroup of $H$
because conjugation by $F_{d,q}$ sends the shift $r\mapsto r+1$ on
the $B$ row to the shift $r\mapsto r+d$. Their common fixed points
therefore give a proper normal subloop. The next lemma explains why
this cannot happen under our standing hypotheses.

\begin{lemma}\label{inner:fixed}
If $1\ne B\trianglelefteq H$, then $\operatorname{Fix}_Q(B)=\{e\}$
and $N_G(B)=H$. In particular, $H$ has no nontrivial
normal $2$-subgroup.
\end{lemma}

\begin{proof}
Put $F=\operatorname{Fix}_Q(B)$. Since $B$ acts by automorphisms,
$F$ contains $e$ and is closed under multiplication and both divisions.
Every element of $N_G(B)$ preserves $F$. In particular $H$ preserves
$F$, so $F$ is a normal subloop. As $B\ne1$, we have $F\ne Q$.
Simplicity therefore gives $F=\{e\}$.

It follows that every element of $N_G(B)$ fixes $e$, so
$N_G(B)\le H$. The reverse inclusion is the normality of $B$ in $H$.
Finally, a $2$-group acting on $Q$ has an even number of common fixed
points, since every orbit of size greater than one has even size.
Thus $B$ cannot be a $2$-group.
\end{proof}

\subsection{Displacements at loop involutions}

For the identities below we also allow $c=e$. We keep the notation
$t=P_c$ and $h_c=L_c^2$.
The product $u=P_b t$ need not have odd order. In the next lemma,
only the identification of $C_H(t)$ with the stabilizer uses simplicity
and $J\ne1$. The identities hold in every automorphic loop.

\begin{lemma}\label{inner:pair}
Let $c$ be a loop involution. Then $t,h_c\in H$, $t^2=1$, and $t$ commutes
with $L_c$ and $R_c$. Moreover, $R_c=tL_c$, $R_c^2=h_c$,
and $C_H(t)$ is the stabilizer of~$c$ in~$H$.

For any loop involution $b$, put $u=P_b t\in H$ and $X={}^{L_c}u$.
Then
\begin{equation}
 {}^t u=u^{-1},\qquad X=P_{cb},\qquad [u,X]=1,\qquad
 {}^J u=u,\qquad {}^J X=X^{-1}.
 \label{form:I1}
\end{equation}
\end{lemma}

\begin{proof}
Since $L_c(e)=R_c(e)=c$ and $L_c(c)=R_c(c)=e$, both $t$ and
$h_c$ fix $e$. Also $t^2=P_{c^2}=1$. Flexibility gives $[L_c,R_c]=1$,
so $t$ commutes with both translations. Thus $tR_c=L_c$ implies
$R_c=tL_c$ and $R_c^2=L_c^2$. The equivariance and injectivity
of the displacements from Lemma~\ref{base:labels} give, for $g\in H$,
\[
 {}^g t=t\quad\Longleftrightarrow\quad P_{g(c)}=P_c
 \quad\Longleftrightarrow\quad g(c)=c .
\]
In particular, every element of $C_H(t)$ commutes with $L_c$ and
$R_c$, since it is an automorphism fixing $c$.

For the second assertion, $t$ inverts $P_b t$ because $P_b^2=t^2=1$.
The product formula gives $P_{cb}={}^{L_c}P_b\,t={}^{L_c}u$.
Also $J$ centralizes $u\in H$ and inverts every displacement.

To prove $[u,X]=1$, write $u=P_b t^{-1}=d_b d_c$. Both labels fix
the point $cb$. Indeed, $d_c=L_cJL_c^{-1}$ fixes $L_c(b)$ because $J$
fixes $b$, and $d_b=R_bJR_b^{-1}$ fixes $R_b(c)$ because $J$ fixes $c$.
Thus $u$ fixes $cb$. As $u\in H$, it centralizes $P_{cb}=X$ by equivariance.
\end{proof}

The identities in \eqref{form:I1} hold for $u$ of arbitrary order.
Also $t$ inverts $X$, since it inverts $u$ and commutes with $L_c$.
In particular, taking $b=n(c)$ for $n\in H$ gives $u=({}^n t)t=[n,t]$.
Thus each such commutator commutes with its conjugate by $L_c$,
and $J$ centralizes the commutator and inverts the conjugate.

\subsection{Triviality of the solvable radical}
For an abelian normal subgroup $B$ of $H$, we want to apply
Lemma~\ref{tools:paired} to $n\mapsto[n,t]$ and its conjugate by
$L_c$. The key is to find a group $K$ in which the centralizer
hypothesis holds. In Lemma~\ref{tools:paired} take $\mathcal A=B$, $\Omega=\operatorname{Sym}(Q)$ and $\kappa=J$.
In fact $J\notin G$, since otherwise $J$ would lie in $H$ and be both an
automorphism and an antiautomorphism. This would force commutativity,
which we ruled out after Proposition~\ref{regular:odd}.

\begin{lemma}\label{inner:paired}
Suppose $1\ne B\trianglelefteq H$ is abelian. Put $C=C_B(t)$,
$K=C_G(C)$ and $\varphi(n)=[n,t]$. Squaring on $B$ is bijective,
$\varphi$ is an endomorphism of $B$, and
\begin{equation}
 B=\varphi(B)C,\qquad B\le K,\qquad L_c\in K,\qquad
 C_K(\varphi(B))\le H. \label{form:I2}
\end{equation}
\end{lemma}

\begin{proof}
The kernel of squaring is a characteristic $2$-subgroup of $B$, hence
normal in $H$. Lemma~\ref{inner:fixed} makes it trivial, so squaring
is bijective by finiteness. As $t$ normalizes the abelian group $B$,
$\varphi(n)=n({}^t n)^{-1}$ defines an endomorphism. In
\[
  n^2=\varphi(n)({}^t n)n
\]
the last two factors commute and conjugation by $t$ interchanges them.
Thus $({}^t n)n\in C$, proving $B=\varphi(B)C$.

Since $B$ is abelian, $B\le K$. Every element of $C$ fixes $c$ by
Lemma~\ref{inner:pair}, so $L_c\in K$. Finally
\[
 C_K(\varphi(B))=C_G(C)\cap C_G(\varphi(B))=C_G(B)\le N_G(B)=H
\]
by Lemma~\ref{inner:fixed}.
\end{proof}

\begin{proposition}\label{inner:radical}
If $|Q|$ is even and $J\ne1$, then the inner mapping group $H$ has
no nontrivial solvable normal subgroup.
\end{proposition}

\begin{proof}
It suffices to exclude a nontrivial abelian normal subgroup. Indeed,
the last nontrivial term of the derived series of a nontrivial solvable
normal subgroup would be abelian and characteristic in that subgroup,
hence normal in $H$.

Suppose that $1\ne B\trianglelefteq H$ is abelian. Choose a loop
involution $c\ne e$ and use the notation of Lemma~\ref{inner:paired}.
By \eqref{form:I2}, both $\varphi$ and
$\psi(n)={}^{L_c}\varphi(n)$ are homomorphisms into $K$. For $b=n(c)$
we have $P_b t=\varphi(n)$. Thus \eqref{form:I1} gives
\[
 [\varphi(n),\psi(n)]=1,\qquad
 {}^J\varphi(n)=\varphi(n),\qquad {}^J\psi(n)=\psi(n)^{-1}.
\]
By \eqref{form:I2} the centralizer $C_K(\varphi(B))$ lies in $H$.
Since $J$ centralizes $H$, each element of this centralizer inverted by
$J$ has square one. Lemma~\ref{tools:paired} gives $\psi(B)=1$, so
$\varphi(B)=1$. Thus $B$ centralizes $t$ and fixes $c\ne e$ by
Lemma~\ref{inner:pair}, contrary to Lemma~\ref{inner:fixed}.
\end{proof}

\subsection{Odd rotations and the loop product}

We now use the absence of nontrivial normal $2$-subgroups in $H$ to find a
nontrivial odd rotation. We also show that every odd rotation occurs
among the products studied in Lemma~\ref{inner:pair}.

\begin{proposition}\label{inner:rotation}
Suppose that $|Q|$ is even and $J\ne1$. For each loop involution $c\ne e$,
the displacement $P_c$ inverts an element of odd prime order in $H$.
Every odd rotation $u$ at a loop involution $c$ has the form $u=P_b P_c$
for some loop involution $b$.
\end{proposition}

\begin{proof}
Suppose $c\ne e$. Then $t\ne1$ by Lemma~\ref{base:labels}, so $t$ is
an involution in $H$. Lemma~\ref{inner:fixed} excludes nontrivial
normal $2$-subgroups of $H$. Lemma~\ref{tools:baer} gives the first assertion.

Now allow $c=e$ as well. Given an odd rotation $u$ at $c$, put
$k=(|u|+1)/2$. Then $b=u^k(c)$ is a loop involution since $u^k\in H$
is an automorphism. Equivariance and $\,{}^t u=u^{-1}$ give
\[
 P_b t=u^k t u^{-k}t=u^{2k}=u .
\]
In particular, \eqref{form:I1} applies to every such $u$.
\end{proof}

For arbitrary loop involutions $b,c$, the left quotient $x=c\backslash b$
and the product $cb$ satisfy $h_c(x)=cb$, where $h_c=L_c^2$. The next lemma
recovers the inner mappings $P_b P_c$ and $\,{}^{h_c}(P_b P_c)$ from these
two points before we know that $h_c=1$.

\begin{lemma}\label{inner:product}
Let $b,c$ be loop involutions and put $u=P_b t$, where $t=P_c$. Then
\begin{equation}
 P_b t=\tau_{L_c^{-1}(b)},\qquad {}^{h_c}(P_b t)=\tau_{cb}.
 \label{form:I3}
\end{equation}
In particular, $C_H({}^{L_c}u)\le C_H({}^{L_c^2}u)$.
\end{lemma}

\begin{proof}
Put $x=L_c^{-1}(b)$. The antiautomorphic inverse property gives
$cx=b=(cx)^{-1}=x^{-1}c$. Since $R_c t=L_c$, we have
$R_c(t(x))=L_c(x)=b=R_c(x^{-1})$, so $t(x)=x^{-1}$. As $t\in H$,
this implies
$\,{}^t R_x=R_{x^{-1}}$ and $\,{}^t P_x=P_x^{-1}$. The right-translation
formula for $P_{cx}$ gives
\[
\begin{aligned}
 P_b t
  &=R_x t R_x^{-1}P_x t
   =R_x({}^t R_x)^{-1}({}^t P_x)\\
  &=R_x R_{x^{-1}}^{-1}P_x^{-1}
   =R_x L_x^{-1}=\tau_x .
\end{aligned}
\]
The last cancellation uses $P_x=L_xR_{x^{-1}}^{-1}$. Since $h_c\in H$,
conjugation by $h_c$ sends $\tau_x$ to $\tau_{h_c(x)}=\tau_{cb}$. This proves
both assertions in \eqref{form:I3}.

The two formulas in \eqref{form:I3} hold in any automorphic loop.
For the centralizer inclusion we use simplicity again. Any $g\in H$ centralizing $\,{}^{L_c}u=P_{cb}$ fixes $cb$
by equivariance and injectivity. It therefore centralizes $\tau_{cb}$,
which by \eqref{form:I3} is $\,{}^{L_c^2}u$.
\end{proof}

\subsection{The point associated with a rotation}
For $u=P_b t$ the two loop involutions $b$ and $u(c)$ need not
coincide. In the example in $A_5$ we have $b=rc$ and
$u(c)=rcr^{-1}=r^2c$. It is $u(c)$ that gives the multiplier $x_u$
of the right translation in that example. In general, applying
\eqref{form:I3} with $u(c)$ in place of $b$ gives
\begin{equation}\label{inner:orbit-square}
  x_u=c\backslash u(c),\qquad
  \tau_{x_u}=P_{u(c)}t=utu^{-1}t=u^2 .
\end{equation}
Thus $x_u$ determines $u^2$, and if $u$ has odd order it determines $u$ itself. Indeed, any odd-order square root of $u^2$ generates
$\langle u^2\rangle$, where squaring is bijective.
Figure~\ref{fig:dihedral} illustrates the action.

{\setlength\intextsep{7pt}
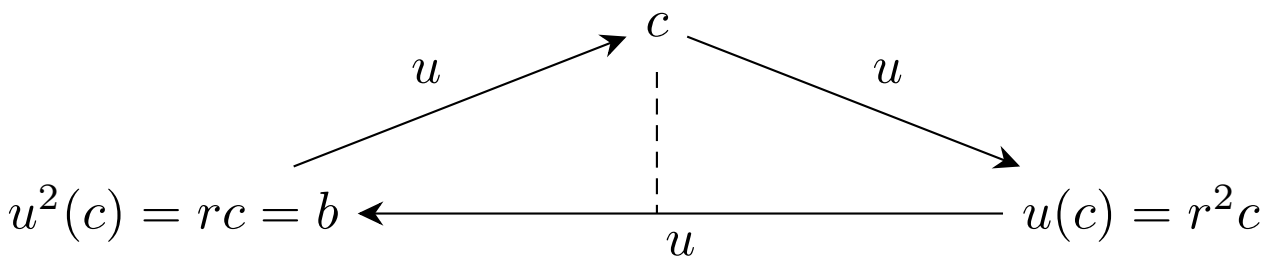
\begin{figure}[H]
\small
\centering
\begin{tikzpicture}[x=1mm,y=0.78mm,arr/.style={-{Stealth[length=1.7mm,width=1.6mm]}}]
\node (top) at (0,16) {$c$};
\node (left) at (-32,0) {$u^2(c)=rc=b$};
\node (right) at (32,0) {$u(c)=r^2c$};
\draw[arr] (top)--node[above right] {$u$} (right);
\draw[arr] (right)--node[below] {$u$} (left);
\draw[arr] (left)--node[above left] {$u$} (top);
\draw[densely dashed] (0,12)--(0,0);
\end{tikzpicture}
\caption{In $A_5$, $u$ rotates and $t$ reflects the orbit since $t(u^i(c))=u^{-i}(c)$.}
\label{fig:dihedral}
\end{figure}}

\section{Translation squares}\label{sec:square}

Fix a loop involution $c\ne e$ and put $t=P_c$. For each loop
involution $b$, the square $h_b=L_b^2$ belongs to $H$. By equivariance,
\[
                   [h_b,t]=P_{h_b(c)}P_c .
\]
Thus the commutator compares the displacements at $c$ and at $b(bc)$.
By injectivity it is trivial exactly when $b(bc)=c$.

\begin{figure}[H]
\centering
\begin{tikzpicture}[x=.96mm,y=0.88mm, every node/.style={inner sep=1.7pt},
 ar/.style={-{Stealth[length=1.6mm,width=1.4mm]}},
 sw/.style={{Stealth[length=1.6mm,width=1.4mm]}-{Stealth[length=1.6mm,width=1.4mm]}}]
\foreach \i/\offset in {t/0,p/47,g/94}{
 \node (\i-0) at (\offset,13) {$B_0$};
 \node (\i-1) at (\offset+13,0) {$B_1$};
 \node (\i-2) at (\offset-13,0) {$B_2$};
}
\draw[sw] (t-1)--(t-2);
\draw[sw] (p-0)--(p-1);
\draw[ar] (g-0)--(g-1);
\draw[ar] (g-1)--(g-2);
\draw[ar] (g-2)--(g-0);
\node at (0,-7) {$t=P_{B_0}$};
\node at (47,-7) {$h_bth_b^{-1}=P_{B_2}$};
\node at (94,-7) {$[h_b,t]$};
\end{tikzpicture}
\caption{Apply $t$ first and $h_bth_b^{-1}$ second. Their product
cycles the $B$ row and fixes the $A$ row pointwise.}
\label{fig:orbits}
\end{figure}
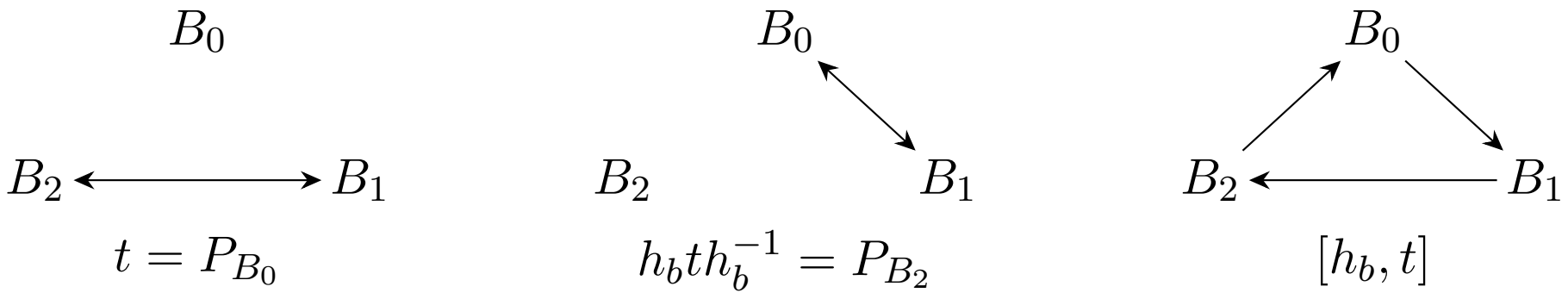

Figure~\ref{fig:orbits} shows the obstruction in the six-element loop
of Example~\ref{base:dihedral}. The two displacements act as reflections
on the $B$ row, and their product moves every point of that row.

\subsection{Changing parentheses}
For each $z\in Q$, write $z=ac$ and define
\[
            \alpha_z=L_z^{-1}L_aL_c,\qquad
            k_z=[t,\alpha_z^{-1}]=t\alpha_z^{-1}t\alpha_z.
\]
Thus $\alpha_z$ is the inner mapping characterized by
$(ac)\alpha_z(x)=a(cx)$. Just as $[h_b,t]$ compares two displacements,
$k_z$ compares $t$ with the displacement at $\alpha_z^{-1}(c)$.

The advantage of keeping $z$ free is that we can test $k_z$ against
every product $u=P_b t$ independently of $z$. We will prove that
$k_z$ commutes with every $u^2$ and has odd order. Only then will we
specialize to $z=bc$, where the exchange of $bc$ and $cb$ gives
\[
                    [h_b,t]=h_c k_{bc}h_c^{-1}.
\]
This puts all the commutators in the same abelian subgroup $Z_t=I_t\cap C_H(I_t)$.
Lemma~\ref{tools:group} will then force them to vanish.

\subsection{Transport along an orbit}
For the next calculations we allow $c=e$. Fix a loop involution $b$ and put $u=P_b t$,
with no assumption on its order. The permutation
\[
                      s=R_{u(c)}R_c^{-1}
\]
replaces the right factor $c$ by $u(c)$ while keeping the left
factor unchanged. The essential point is that iterating this
\emph{same} permutation follows the entire orbit of $c$ under $u$.

To describe the action of $s$ at a point $z$, write each input as
$zy$ and express the output with the same left factor $z$. The
permutation $\xi$ of the right factors is thus defined by
\[
                 s(zy)=z\,\xi(y),\qquad \xi=L_z^{-1}sL_z.
\]
The values at $c$ and $e$ record how $s$ moves $zc$ and $z$, respectively.

\begin{lemma}[Transport along an orbit]\label{squares:transport}
\textup{(a)} For every integer $i$,
\[
             R_{u^i(c)}=s^iR_c,\qquad s^i(zc)=z\,u^i(c)
             \quad(z\in Q).
\]
\textup{(b)} For $x_u=c\backslash u(c)$ and $\xi=L_z^{-1}sL_z$,
\[
              \xi(c)=u(c),\qquad \xi(e)=\alpha_z(x_u),\qquad
              [\xi,u^2]=1.
\]
\end{lemma}

\begin{proof}
\textit{(a)} In the notation of \eqref{form:I1}, $X=L_cuL_c^{-1}=P_{cb}$
commutes with $u$ and is inverted by $t$. Since $R_c=tL_c$, this gives
$R_cuR_c^{-1}=X^{-1}$. As $u$ is an automorphism,
\[
 R_{u^i(c)}=u^iR_cu^{-i}=u^iX^iR_c=(uX)^iR_c.
\]
The case $i=1$ identifies $uX$ with $s$. Evaluating at $z$ gives the
second equality.

\textit{(b)} By part~(a), $z\,\xi^i(c)=s^i(zc)=z\,u^i(c)$, so
$\xi^i(c)=u^i(c)$ for every $i$. In particular $\xi(c)=u(c)$.
To compute $\xi(e)=z\backslash s(z)$, write $z=ac$. Then
\[
        z\,\xi(e)=s(z)=a\,u(c)=a(cx_u)=z\,\alpha_z(x_u).
\]

For the commutation relation we use the first two steps of the orbit.
Each $u^i(c)$ is a loop involution. Thus
\[
            \rho_i=s^iR_c\xi^i R_c^{-1}=R_{u^i(c)}\xi^iR_c^{-1}
\]
lies in $H$, since it sends $e$ successively to $c$, $u^i(c)$ and $e$.
In particular, both $\rho_1$ and $s\rho_1s^{-1}=\rho_2\rho_1^{-1}$
centralize $J$. It follows that $\rho_1$ centralizes $J$ and $s^{-1}Js$,
and therefore their product $s^{-1}JsJ$.

To identify this product, recall from part~(a) that $s=uX$.
Inversion centralizes $u$ and inverts $X$ by \eqref{form:I1}, so
\[
             s^{-1}JsJ=(uX)^{-1}uX^{-1}=X^{-2}=R_cu^2R_c^{-1}.
\]
Since $s$ commutes with $X$, the permutation
$s^{-1}\rho_1=R_c\xi R_c^{-1}$ centralizes the same product.
Conjugation by $R_c^{-1}$ gives the claim.
\end{proof}

\subsection{Centralizing the odd rotations}
Write $w=\xi(e)=\alpha_z(x_u)$. The only consequence of the last
commutation relation needed here is that $u^2$ fixes $w$, since
$u^2$ fixes $e$. We now compare the actions of $\xi$ and $u$ on
the label $d_c$. Their agreement at $c$ will tell us what $t$ does
to $w$.

\begin{lemma}\label{squares:shift}
In the notation of Lemma~\ref{squares:transport}\textup{(b)},
\[
  t(w)=w^{-1},\qquad \tau_w={}^{\alpha_z}(u^2).
\]
Consequently
\begin{equation}
  [k_z,(P_b t)^2]=1
       \qquad\text{for every loop involution }b\text{ and every }z\in Q.
  \label{form:I4}
\end{equation}
In particular, $k_z$ centralizes $I_t$ for every $z\in Q$.
\end{lemma}

\begin{proof}
The equality $\xi(c)=u(c)$ determines how $\xi$ conjugates the label $d_c=tJ$.
Since $t$ inverts $u$ and $J$ centralizes it, $d_c$ inverts $u$.
Label equivariance gives
\[
  {}^\xi d_c=d_{\xi(c)}=d_{u(c)}={}^u d_c=u^2d_c .
\]
Applying $\xi d_c=u^2d_c\xi$ to $e$ gives $w=u^2(d_c(w))$.
Since $u^2(w)=w$, cancellation gives $d_c(w)=w$, or equivalently
$t(w)=w^{-1}$.

To pass from this point identity to a commutation relation, use
$w=\alpha_z(x_u)$ and \eqref{inner:orbit-square} to obtain
\[
 \tau_w={}^{\alpha_z}\tau_{x_u}={}^{\alpha_z}(u^2),\qquad
 {}^t\tau_w=\tau_{t(w)}=\tau_{w^{-1}}=\tau_w^{-1}.
\]
Consequently $\alpha_z^{-1}t\alpha_z$ inverts $u^2$. Since $t$ also
inverts $u^2$, their product $k_z$ centralizes $u^2$.

Every $u\in I_t$ has the form $P_b t$ by the second assertion of
Proposition~\ref{inner:rotation}. For such $u$, the identity
$u=(u^2)^{(|u|+1)/2}$ gives the last assertion.
\end{proof}

The square in \eqref{form:I4} is important. In the next argument
we need to commute $k_z$ past $(P_d t)^2$ before knowing the order
of $P_d t$. Centralizing $I_t$ alone would leave this step unjustified.

\subsection{Odd order of the commutator}
If $k_z$ had even order, its cyclic subgroup would contain a unique
involution $v$. Replacing $t$ by $tv$ would preserve all the odd
rotations at $t$. We will find an extra rotation at $tv$, although
$t$ and $tv$ are conjugate and must invert equally many elements of odd~order.

\begin{lemma}\label{squares:odd}
Let $Q$ be a finite simple automorphic loop of even order with
$J\ne1$. For every loop involution $c$ and every $z\in Q$,
the commutator $k_z=[P_c,\alpha_z^{-1}]$ has odd order.
\end{lemma}

\begin{proof}
Fix $z$ and write $k=k_z$. We have $tkt=k^{-1}$, and $tk$ is the conjugate
$\alpha_z^{-1}t\alpha_z$ of $t$ in $H$. In fact $tk^i$ is conjugate to $t$
in $H$ for every $i\ge0$. Starting from $i=0,1$, this follows by induction
using $k^{-1}(tk^i)k=tk^{i+2}$.

Suppose $k$ has even order. Then $v=k^{|k|/2}$ is a nonidentity involution.
It commutes with $t$, since $t$ inverts $k$ and $v=v^{-1}$. The preceding
conjugacy shows that $tv=P_b$ for some loop involution $b$. Indeed, each
$H$-conjugate of $P_c$ has the form $P_{g(c)}$ with $g\in H$.

We must realize $v$ itself as a displacement before applying
Proposition~\ref{inner:rotation} to it. This is where injectivity
enters. Since $P_b=tv$ commutes with $t$, we have
\[
                      P_{t(b)}=tP_bt^{-1}=P_b.
\]
Simplicity and $J\ne1$ now give $t(b)=b$ by Lemma~\ref{base:labels}.
As $R_ct=L_c$, this says $cb=bc$. Consequently $(bc)^{-1}=cb=bc$.
Also $t$ commutes with $L_b$, so the product formula gives
\[
                   P_{bc}={}^{L_b}t\,P_b=tP_b=v.
\]
Thus $v=P_a$ for a loop involution $a=bc\ne e$.

Since $v$ is a power of $k$, Lemma~\ref{squares:shift} gives
$v\in C_H(I_t)$. Thus $tv$ inverts each member of $I_t$. Conjugation by
an element of $H$ taking $t$ to $tv$ maps $I_t$ bijectively onto $I_{tv}$.
The inclusion $I_t\subseteq I_{tv}$ is therefore an equality by finiteness.

Now Proposition~\ref{inner:rotation} gives $1\ne u_0\in I_v$ and a loop
involution $d$ such that $u_0=pv$ with $p=P_d$. By \eqref{form:I4}, $v$
centralizes $(pt)^2$. It also centralizes $t$, so $[v,ptp]=1$ since
$ptp=(pt)^2t$. Conjugating by $p$ and using $p^2=1$ gives
\[
  [t,pvp]=1,\qquad [t,(pv)^2]=[t,(pvp)v]=1,
\]
where the second equality uses $[t,v]=1$. Thus $t$ centralizes $u_0^2$
and hence $u_0$, since $u_0$ has odd order. As $v$ inverts $u_0$, so does $tv$.
This puts $u_0$ in $I_{tv}=I_t$. The element $t$ would both centralize and
invert $u_0$, contradicting $u_0\ne1$ and the odd order of $u_0$.
\end{proof}

\subsection{Where simplicity is needed}
Return to the two rows of Example~\ref{base:dihedral}, with $b=B_1$
and $c=B_0$. For $z=bc=A_{-m}$ the four product rules give
\[
       \alpha_z=L_{A_{-m}}^{-1}L_{B_1}L_{B_0}=F_{m,1-m}=h_b.
\]
Indeed, $L_{B_1}L_{B_0}$ sends $A_r$ to $A_{m(r-1)}$ and $B_r$ to
$B_{1+mr}$. The map $L_{A_{-m}}^{-1}$ adds $m$ to the $A$ index and subtracts $m$ from the $B$ index. Since $m^2=1$, this $\alpha_z$ is
its own inverse. Composing its two occurrences with $t$ gives
\[
              k_{bc}=t\alpha_z^{-1}t\alpha_z=F_{1,2(m-1)}.
\]
For $n=3$, $m=2$, this is the inverse of the three-cycle in
Figure~\ref{fig:orbits}. It has odd order but is nontrivial.

Now take $n=8$ and $m=3$. The resulting automorphic loop has order
$16$ and nontrivial inversion. With $z=bc=(0,5)$ we obtain
\[
                 k_z(A_r)=A_r,\qquad k_z(B_r)=B_{r+4}.
\]
Thus $|k_z|=2$, so Lemma~\ref{squares:odd} fails without simplicity.
The proof breaks down when we try to recover a point from its
displacement. Indeed, with $v=k_z$ we have
\[
              tv=P_{B_2}=P_{B_6},\qquad t(B_2)=B_6\ne B_2 .
\]
Thus $P_{B_2}$ commutes with $t$, yet $t$ moves $B_2$.
In fact
$B_2c=A_2$ and $cB_2=A_6$, so $(B_2c)^2=A_4\ne e$.
Nor can another loop involution $a$ give
$P_a=v$. Every $P_{B_r}$ interchanges $A_1$ and $A_7$, whereas $v$
fixes them. The remaining possibilities $A_0$ and $A_4$ both have
trivial displacement.

\subsection{Exchanging the involutions}
Return to our simple loop. Since $t$ inverts $k_z$,
Lemmas~\ref{squares:shift} and~\ref{squares:odd} put $k_z$ in $Z_t$
for every $z$. Taking $z=bc$ brings in $(bc)c=h_c(b)$.
This gives the square at $c$, whereas we need the square at $b$.
The equality $(bc)^{-1}=cb$ will let us exchange the squares while
keeping $t=P_c$ fixed.

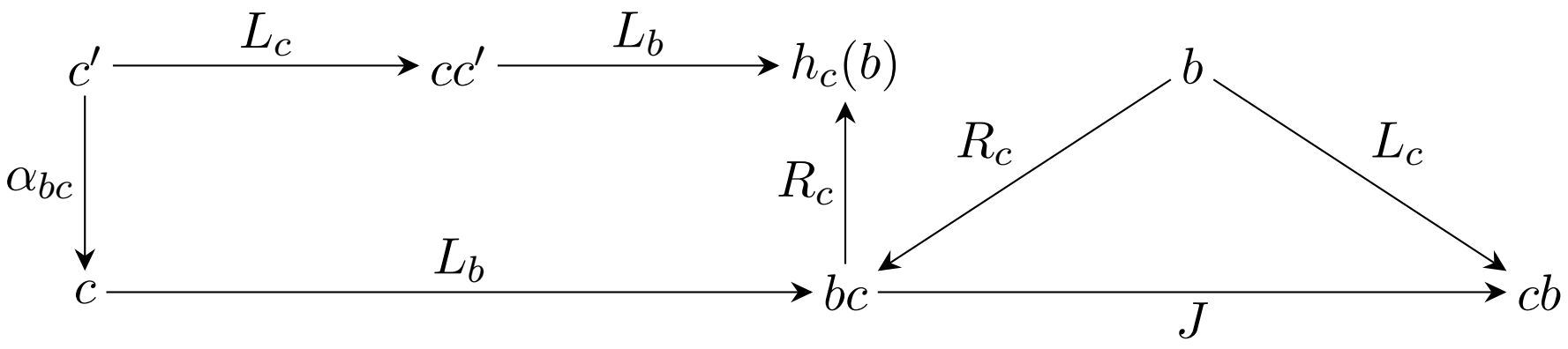
\begin{figure}[H]
\centering
\begin{tikzpicture}[x=1mm,y=1mm, every node/.style={inner sep=2pt},
 arr/.style={-{Stealth[length=1.65mm,width=1.55mm]}}]
\node (cp) at (0,17) {$c'$};
\node (cc) at (28,17) {$cc'$};
\node (hb) at (57,17) {$h_c(b)$};
\node (c) at (0,0) {$c$};
\node (bc) at (57,0) {$bc$};
\node (cb) at (109,0) {$cb$};
\node (b) at (83,17) {$b$};
\draw[arr] (cp)--node[above] {$L_c$} (cc);
\draw[arr] (cc)--node[above] {$L_b$} (hb);
\draw[arr] (cp)--node[left] {$\alpha_{bc}$} (c);
\draw[arr] (c)--node[above] {$L_b$} (bc);
\draw[arr] (bc)--node[left] {$R_c$} (hb);
\draw[arr] (b)--node[above left] {$R_c$} (bc);
\draw[arr] (b)--node[above right] {$L_c$} (cb);
\draw[arr] (bc)--node[below] {$J$} (cb);
\end{tikzpicture}
\caption{On the left, both paths from $c'=\alpha_{bc}^{-1}(c)$
end at $h_c(b)$, so $cc'=b\backslash h_c(b)$. On the right, inversion swaps the products.}
\label{fig:exchange}
\end{figure}

\begin{proposition}\label{squares:exchange}
Let $b,c$ be loop involutions and $t=P_c$. Then
\[
  [h_b,t]=[P_b,h_c]={}^{h_c}k_{bc}\in Z_t.
\]
\end{proposition}

\begin{proof}
Put $p=P_b$ and $z=bc$. Then $\alpha_z=L_{bc}^{-1}L_bL_c$.
Set $c'=\alpha_z^{-1}(c)$, also a loop involution. Since $R_c^2=h_c$,
\[
  cc'=L_c\alpha_z^{-1}(c)
      =L_b^{-1}\bigl((bc)c\bigr)=L_b^{-1}\bigl(h_c(b)\bigr).
\]
Apply the first formula in \eqref{form:I3} at base point $b$ to the loop
involution $h_c(b)$. Since $cc'=b\backslash h_c(b)$, this gives
$\tau_{cc'}=P_{h_c(b)}p$. Applying the second formula at base point $c$
to $c'$ gives $\tau_{cc'}={}^{h_c}(P_{c'}t)$. As $P_{h_c(b)}={}^{h_c} p$ and
$P_{c'}=\alpha_z^{-1}t\alpha_z$, we obtain
\begin{equation}
  [h_c,p]=P_{h_c(b)}p=\tau_{cc'}={}^{h_c}(P_{c'}t)={}^{h_c}(k_z^{-1}).
  \label{form:I5}
\end{equation}

This is the left side of Figure~\ref{fig:exchange}. Simply renaming $b,c$
would change $I_t$ to $I_p$. Instead, on the right of the figure
we have $(cb)^{-1}=bc$, so \eqref{form:I3} gives
\[
  {}^{h_c}(pt)=\tau_{cb}=\tau_{bc}^{-1}
     =\bigl({}^{h_b}(tp)\bigr)^{-1}={}^{h_b}(pt).
\]
As $h_c$ commutes with $t$ and $h_b$ with $p$, this says
$h_c p h_c^{-1}t=ph_bth_b^{-1}$. Multiplying on the left by $p$ and on the
right by $t$ gives
\[
  [h_b,t]=[p,h_c]={}^{h_c} k_{bc},
\]
where we used \eqref{form:I5} in the last step. Lemmas~\ref{squares:shift}
and~\ref{squares:odd} give $k_{bc}\in Z_t$, since $t$ inverts $k_{bc}$.
Conjugation by $h_c\in C_H(t)$ preserves $I_t$ and hence $Z_t$, proving
the assertion.
\end{proof}

The dependence on $b$ is now confined to the choice of a generator.
For fixed $c$, the same abelian group $Z_t$ contains all the
commutators, exactly as required in Lemma~\ref{tools:group}.

\subsection{The subgroup generated by the squares}
\begin{lemma}\label{squares:group}
The subgroup $Y=\langle h_b\mid b^2=e\rangle$ is normal in $H$ and
fixes every loop involution $c$.
\end{lemma}

\begin{proof}
Conjugation by $g\in H$ sends $h_b$ to $h_{g(b)}$, so $Y\trianglelefteq H$.
Fix $c$ and put $t=P_c$. Proposition~\ref{squares:exchange} places
$[h_b,t]$ in $Z_t$ for every generator $h_b$. By
Proposition~\ref{inner:radical}, $H$ has no nontrivial abelian normal
subgroup. Lemma~\ref{tools:group} with $\Sigma=\{h_b\mid b^2=e\}$
gives $Y\le C_H(t)$.
By Lemma~\ref{inner:pair} this says that $Y$ fixes $c$.
\end{proof}

\begin{theorem}\label{squares:translations}
Let $Q$ be a finite simple automorphic loop of even order with $J\ne1$.
Then $L_c^2=R_c^2=1$ for every loop involution $c$.
\end{theorem}

\begin{proof}
By Lemma~\ref{regular:parity} there is a loop involution $b\ne e$.
By Lemma~\ref{squares:group}, $Y$ is normal in $H$ and fixes $b$.
Thus $Y=1$ by Lemma~\ref{inner:fixed}, and
$R_c^2=L_c^2=h_c=1$ by Lemma~\ref{inner:pair}.
\end{proof}

\section{Coprime translations}\label{sec:coprime}

We seek one nonidentity $R_x$ commuting with $L_b$ for \emph{every}
loop involution $b$. Choosing $x$ of odd order controls only the orbit
of $e$ under $R_x$. We need to control all its orbits.

First, the odd rotations at one loop involution $c\ne e$ give a set
$S_c$ of candidates for $x$ (Lemma~\ref{coprime:transport}). Next we
keep $x$ fixed but vary the rotation with $z$ to prove $R_x^n(z)=zx^n$
at every point (Proposition~\ref{coprime:powers}). Finally, $n=|x|$
gives odd order for $R_x$ and $n=-1$ gives the inverse property.
Since $L_b^2=1$ by Theorem~\ref{squares:translations}, coprimality
gives the required commutation (Lemma~\ref{coprime:mixed}).

\subsection{From rotations to points}

Keep $t=P_c$ as in Table~\ref{tab:notation}. We include $1$ in $I_t$
because we shall use all powers of a rotation. Consider the set
\[
  S_c=\{x\in Q\mid t(x)=x^{-1},\ |P_x|\text{ is odd}\}.
\]
The condition $t(x)=x^{-1}$ is equivalent to $(cx)^{-1}=cx$ because
$R_c t(x)=cx$ and $(cx)^{-1}=R_c(x^{-1})$. In that case
\begin{equation}
  \tau_x=P_{cx}t=L_c P_xL_c^{-1}. \label{form:C1}
\end{equation}
The first equality is \eqref{form:I3} with $b=cx$, and the second
follows from \eqref{base:product} and $t^2=1$.

For $u\in I_t$ write $u=P_b t$ by Proposition~\ref{inner:rotation}.
Put $X=L_c uL_c^{-1}$ and $s=uX$. At a point $z$, the right factor
taking $z$ to $s(z)$ is $w=\xi(e)$, where $\xi=L_z^{-1}sL_z$.
We first show that $u$ fixes $w$.

Theorem~\ref{squares:translations}
gives $L_c^2=1$, so conjugation by $L_c$ now interchanges $u$
and $X$. Since $R_c=tL_c$ and $t$ inverts both, we have
\begin{equation}
  R_c uR_c^{-1}=X^{-1},\qquad
  R_c XR_c^{-1}=u^{-1}. \label{form:C2}
\end{equation}

\begin{lemma}\label{coprime:commutation}
For every $u\in I_t$ and $z\in Q$,
\begin{equation}
  [\xi,u]=[\xi,X]=1. \label{form:C3}
\end{equation}
In particular $u(w)=w$.
\end{lemma}

\begin{proof}
Lemma~\ref{squares:transport}(b) gives $[\xi,u^2]=1$. Since $u$ has odd
order, it is a power of $u^2$, so $[\xi,u]=1$. By \eqref{form:C2},
$R_c\xi R_c^{-1}$ commutes with $X$, as does $s=uX$ by~\eqref{form:I1}.
Their product $\rho=sR_c\xi R_c^{-1}$ therefore commutes with~$X$.

The permutation $\rho$ is the element $\rho_1\in H$ constructed in
the proof of Lemma~\ref{squares:transport}(b). Lemma~\ref{inner:product} gives
$C_H(X)\le C_H({}^{L_c^2}u)=C_H(u)$. Hence $\rho$ centralizes $u$,
as does $s^{-1}\rho=R_c\xi R_c^{-1}$. Conjugating back by
\eqref{form:C2} gives $[\xi,X]=1$. Finally $u(w)=\xi(u(e))=\xi(e)=w$.
\end{proof}

For a fixed $z$ the same inner mapping $\alpha_z=L_z^{-1}L_{z/c}L_c$
works for every rotation. Lemmas~\ref{squares:transport}(b)
and~\ref{squares:shift} give
\begin{equation}
  w=\alpha_z(x_u),\qquad t(w)=w^{-1},\qquad
  \tau_w={}^{\alpha_z}(u^2). \label{form:C4}
\end{equation}
We use these identities to show that $w$ ranges over exactly $S_c$.

\begin{lemma}\label{coprime:transport}
The map $u\mapsto x_u=c\backslash u(c)$ is a bijection from $I_t$ onto
$S_c$ and $|x_u|=|u|$. For each $z\in Q$, the automorphism $\alpha_z$
permutes $S_c$, with $\alpha_z(x_u)=x_{{}^{\alpha_z}u}$.
\end{lemma}

\begin{proof}
Since $cx_u=u(c)$ is a loop involution, $t(x_u)=x_u^{-1}$.
Combining \eqref{inner:orbit-square} with \eqref{form:C1} gives
\begin{equation}
  \tau_{x_u}=P_{u(c)}t=u^2,\qquad
  P_{x_u}=L_c^{-1}u^2L_c. \label{form:C5}
\end{equation}
Thus $x_u\in S_c$ and $|x_u|=|P_{x_u}|=|u|$ by Lemma~\ref{base:labels}.

Conversely, for $y\in S_c$ put $v=\tau_y=L_c P_yL_c^{-1}$.
Then $v\in H$ has odd order and $\,{}^t v=\tau_{y^{-1}}=v^{-1}$.
It has a unique odd-order square root $u=v^{(|v|+1)/2}$, since any
such root generates the same cyclic group as its square. We have
$u\in I_t$ and
\[
  P_{u(c)}t=u^2=\tau_y=P_{cy}t .
\]
Injectivity of the displacements gives $u(c)=cy$, so $x_u=y$. By
\eqref{form:C5} this square root recovers $u$ from $x_u$.

Now $w=\alpha_z(x_u)$ has odd order and $t(w)=w^{-1}$, so $w\in S_c$.
By \eqref{form:C4} the unique odd-order square root of $\tau_w$ is
$\,{}^{\alpha_z}u$. This proves the last formula, and finiteness gives
$\alpha_z(S_c)=S_c$.
\end{proof}

\subsection{The bijection in \texorpdfstring{$A_5$}{A5}}
Take $c=(12)(34)$ as in Example~\ref{base:A5}. Since $P_x$ and $x$
have the same order, $S_c$ consists of the odd-order elements $a$
with $cac=a^{-1}$. Write $\iota_a$ for conjugation by $a$. The
bijection of Lemma~\ref{coprime:transport} becomes
\[
 I_t\longrightarrow S_c,\qquad
 \iota_a\longmapsto c\,\iota_a(c)=cac\,a^{-1}=a^{-2}.
\]
The whole set fits into three rows. A $3$-cycle inverted by $c$ must
have invariant support, hence moves $5$ and one of the two pairs
interchanged by $c$. For a $5$-cycle, start at $5$. Reading in reverse
must have the same effect as applying $c$ to the letters, so the first
two choices determine the last two.

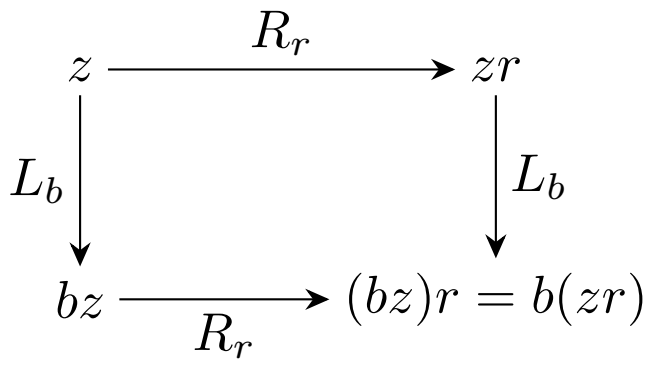
\begin{figure}[H]
\centering\small
\begin{minipage}[c]{.58\linewidth}
\centering
\renewcommand{\arraystretch}{1.24}
\begin{tabular}{@{}lcc@{}}
\toprule
$a\in S_c$ & Number & $x_{\iota_a}$\\
\midrule
$e$ & $1$ & $e$\\
$(125)^{\pm1},\ (345)^{\pm1}$ & $4$ & $a$\\
$(5\,i\,j\,c(j)\,c(i))$ & $8$ & $a^3$\\
\bottomrule
\end{tabular}
\end{minipage}\hfill
\begin{minipage}[c]{.40\linewidth}
\centering
\begin{tikzpicture}[every node/.style={inner sep=2.5pt},
 arr/.style={-{Stealth[length=1.6mm,width=1.4mm]}}]
\node (z) at (0,0) {$z$};
\node (zr) at (2.75,0) {$zr$};
\node (bz) at (0,-1.52) {$bz$};
\node (bzr) at (2.75,-1.52) {$(bz)r=b(zr)$};
\draw[arr] (z)--node[above] {$R_r$} (zr);
\draw[arr] (z)--node[left] {$L_b$} (bz);
\draw[arr] (bz)--node[below] {$R_r$} (bzr);
\draw[arr] (zr)--node[right] {$L_b$} (bzr);
\end{tikzpicture}
\end{minipage}
\caption{The thirteen rotations and their points in $A_5$. In the
last row $i\in\{1,2,3,4\}$ and $j\in\{1,2,3,4\}\setminus\{i,c(i)\}$.
For $r=(345)$, $x_{\iota_r}=r$ and the square commutes for every $b$.}
\label{fig:A5}
\end{figure}

In Figure~\ref{fig:A5} the square commutes by associativity. In the
loop we must first recover the powers of the horizontal translation
and then use coprimality to make the square commute for every loop
involution $b$.

\subsection{Recovering powers of translations}

We know that $s(z)=zw$. To make $s$ and $R_w$ agree along the
entire orbit of $z$, it suffices to show that they commute. The
first factor of $s=uX$ commutes with $R_w$ because $u$ fixes $w$
(Lemma~\ref{coprime:commutation}). For the second factor $X=P_{cb}$
we use a general fact about displacements. Comparing $ba$ and
$ba^{-1}$ gives equal squares for $P_a$ and its conjugate by $L_b$.
When $P_a$ has odd order, those squares determine the permutations.

\begin{lemma}\label{coprime:product}
In any automorphic loop, suppose $a,b\in Q$, the displacement $P_a$ has odd order and $P_b$
commutes with both $P_a$ and $\tau_a$. Then
\begin{equation}
  [R_a,P_b]=[L_b,P_a]=1,\qquad P_{ba}=P_aP_b. \label{form:C6}
\end{equation}
\end{lemma}

\begin{proof}
Since $R_a$ and $R_{a^{-1}}$ commute and $R_aR_{a^{-1}}^{-1}=\tau_a P_a$
centralizes $P_b$, the two conjugates of $P_b$ coincide. Put
\[
 \Pi_R={}^{R_a}P_b={}^{R_{a^{-1}}}P_b,\qquad \Pi_L={}^{L_b}P_a .
\]
The two product formulas at $ba$ and $ba^{-1}$ give
\[
 \Pi_LP_b=\Pi_RP_a,\qquad \Pi_L^{-1}P_b=\Pi_RP_a^{-1}.
\]
Eliminating $\Pi_R$ gives $\Pi_L^2=P_bP_a^2P_b^{-1}=P_a^2$.
For $m=|P_a|=|\Pi_L|$ odd, raising both squares to the power
$(m+1)/2$ gives $\Pi_L=P_a$. Hence $\Pi_R=P_b$, proving \eqref{form:C6}.
\end{proof}

\begin{lemma}\label{coprime:orbit}
For $u\in I_t$ and $z\in Q$, let $s=uX$, $\xi=L_z^{-1}sL_z$ and
$w=\xi(e)$ as above. Then
\begin{equation}
  [R_w,s]=1. \label{form:C7}
\end{equation}
For every $n\in\mathbb Z$ we have
\begin{equation}
  R_w^n(z)=s^n(z)=L_z(\xi^n(e))=zw^n. \label{form:C8}
\end{equation}
\end{lemma}

\begin{proof}
Choose $b$ with $b^2=e$ and $u=P_b t$, so $X=P_{cb}$. We apply
Lemma~\ref{coprime:product} to $(w,cb)$. By Lemma~\ref{coprime:transport},
$P_w$ has odd order. Since $\xi(e)=w$, we have $P_w=\xi J\xi^{-1}J$.
By \eqref{form:C3}, $\xi$ commutes
with $X$, and $J$ inverts $X$. Thus $\xi J\xi^{-1}$ also inverts $X$, and
$P_w$ centralizes $X$ as the product of two permutations inverting it.
Finally $u(w)=w$ implies $[P_w,u]=1$. Conjugating by $L_c$ and
using \eqref{form:C1} gives $[\tau_w,X]=1$. Lemma~\ref{coprime:product}
therefore gives $[R_w,X]=1$. Since $[R_w,u]=1$, we obtain $[R_w,s]=1$.

For $n\in\mathbb Z$ replace $u$ by $u^n\in I_t$.
By \eqref{form:C5} and \eqref{base:step-power},
\[
  P_{x_{u^n}}=L_c^{-1}u^{2n}L_c
      =P_{x_u}^n=P_{(x_u)^n},
\]
so $x_{u^n}=(x_u)^n$. Since $[u,X]=1$, the permutations $s,\xi$ become
$u^nX^n=s^n$ and $L_z^{-1}s^nL_z=\xi^n$, respectively. The automorphism
$\alpha_z$ is unchanged. Hence \eqref{form:C4} gives
\[
  \xi^n(e)=\alpha_z(x_{u^n})=\alpha_z((x_u)^n)=w^n .
\]
The permutation $R_w^{-1}s$ fixes $z$, so every integer power of it
fixes $z$. By \eqref{form:C7} its $n$th power is $R_w^{-n}s^n$. Thus
$R_w^n(z)=s^n(z)$, and the definition of $\xi$ gives
$s^n(z)=L_z(\xi^n(e))=zw^n$.
\end{proof}

So far $z$ and $u$ determine the multiplier $w=\alpha_z(x_u)$.
We now reverse the choice. Fix the multiplier and choose a rotation
at each $z$. In Figure~\ref{fig:A5} the same $\iota_r$ works everywhere.

\begin{proposition}\label{coprime:powers}
Let $c\ne e$ be a loop involution. For all $y\in S_c$ and $n\in\mathbb Z$,
\begin{equation}
  R_{y^n}=R_y^n,\qquad L_{y^n}=L_y^n. \label{form:C9}
\end{equation}
\end{proposition}

\begin{proof}
Fix $y\in S_c$. At any given $z\in Q$, Lemma~\ref{coprime:transport}
lets us choose $u\in I_t$ with $x_u=\alpha_z^{-1}(y)$. Now
\eqref{form:C4} gives $w=y$, so \eqref{form:C8} gives
$R_y^n(z)=zy^n$. The choice of $u$ has disappeared from this equality.
It holds for every $z$, proving $R_y^n=R_{y^n}$.

Conjugation by $J$ yields $L_{y^{-1}}^n=L_{y^{-n}}$. At $n=-1$ this
says $L_{y^{-1}}^{-1}=L_y$. Replacing $n$ by $-n$ in the conjugated
identity gives $L_{y^n}=L_y^n$.
\end{proof}

\subsection{Coprimality and associativity}

A point $x$ has the \emph{inverse property} if $R_{x^{-1}}=R_x^{-1}$
and $L_{x^{-1}}=L_x^{-1}$. By Proposition~\ref{coprime:powers} with
$n=-1$ every point of $S_c$ has this property. So does every loop
involution by Theorem~\ref{squares:translations}.

It suffices to follow the commutator at three points. Fixing $e$
makes it an automorphism. Fixing $x$ and $y$ then makes it commute
with both translations, allowing powers in either entry.

\begin{lemma}\label{coprime:mixed}
In any finite automorphic loop, if $x,y$ both have the inverse property, the order of $[R_x,L_y]$
divides both $|R_x|$ and $|L_y|$. Hence $R_x$ and $L_y$ commute
if their orders are coprime.
\end{lemma}

\begin{proof}
Put $k=[R_x,L_y]=R_xL_yR_x^{-1}L_y^{-1}$. Reading from right to left gives
\[
 \begin{array}{rcccccccc}
  e &\xrightarrow{L_y^{-1}}& y^{-1}
    &\xrightarrow{R_x^{-1}}& y^{-1}x^{-1}
    &\xrightarrow{L_y}& x^{-1}
    &\xrightarrow{R_x}& e,\\
  x &\longrightarrow& y^{-1}x &\longrightarrow& y^{-1}
    &\longrightarrow& e &\longrightarrow& x,\\
  y &\longrightarrow& e &\longrightarrow& x^{-1}
    &\longrightarrow& yx^{-1} &\longrightarrow& y.
 \end{array}
\]
For example, the third step of the first row uses $L_yL_{y^{-1}}=1$,
and the last step of the third row uses $R_xR_{x^{-1}}=1$.

Thus $k\in H$ fixes $x,y$ and commutes with $R_x,L_y$. Iterating
$R_xL_y=kL_yR_x$ in either variable gives
\[
  k^n=[R_x^n,L_y]=[R_x,L_y^n]\qquad(n\ge0).
\]
Taking $n=|R_x|$ and $n=|L_y|$ proves the two divisibilities.
\end{proof}

We chose $S_c$ using just one $c$. A single nonidentity $x\in S_c$
now gives a translation $R_x$ commuting with $L_b$ for \emph{every}
loop involution $b$.

\begin{proposition}\label{coprime:even}
A finite simple automorphic loop of even order with nontrivial inversion
is a group.
\end{proposition}

\begin{proof}
Fix a loop involution $c\ne e$ and choose $1\ne u\in I_t$ by
Proposition~\ref{inner:rotation}. Take $x=x_u$ once and for all.
Lemma~\ref{coprime:transport} gives $x\in S_c$ and $m=|x|=|u|>1$ odd.
By \eqref{form:C9}, $R_x^m=R_{x^m}=1$. Thus $R_x$ has odd order, and
it moves $e$ to $x\ne e$. For each loop involution $b$
the order of $L_b$ divides two. Both $x$ and $b$ have the inverse
property, so Lemma~\ref{coprime:mixed} gives
\[
  [R_x,L_b]=1\qquad\text{for every } b=b^{-1}.
\]

Let $N=\langle L_b\mid b=b^{-1}\rangle$. Each $a\in H$ permutes
the loop involutions and satisfies $aL_ba^{-1}=L_{a(b)}$. Hence $H$
normalizes $N$. Since $L_c\in N$ moves $e$, we have
$H\lneq NH\le N_G(N)$. Maximality of $H$ by Lemma~\ref{base:primitive}
gives $NH=N_G(N)=G$. Thus $N$ is a nontrivial normal subgroup of $G$,
and its centralizer contains $R_x\ne1$. Corollary~\ref{regular:centralizer}
therefore forces $Q$ to be associative.
\end{proof}

\subsection{Conclusion}
We now drop the parity and inversion assumptions imposed in
Section~\ref{sec:inner}.

\begin{proof}[Proof of Theorem~\ref{thm:main}]
The one-element loop is a group. For $|Q|>1$ odd, apply
Proposition~\ref{regular:odd}. For $|Q|$ even and $J\ne1$, apply
Proposition~\ref{coprime:even}.

It remains to consider $J=1$. By Lemma~\ref{base:inverse} the product
is commutative, and every element squares to $e$. This case also follows
from the solvability theorem of Grishkov, Kinyon and Nagy~\cite{GKN},
since a nontrivial solvable simple loop is cyclic of prime order, here
necessarily two. To keep the proof independent of the classification
of finite simple groups, we use the direct proof of
Proposition~\ref{two:exponent} in Appendix~\ref{sec:two}. Thus in all
cases the original multiplication makes $Q$ a group.
\end{proof}

\section{Consequences and outlook}\label{sec:outlook}

The same passage to simple factors that gave
Corollary~\ref{intro:lagrange} also settles the element-order part of
Kinyon, Kunen, Phillips and Vojtěchovský's
Problem~10.3~\cite{KKPV}.

\begin{corollary}[Cauchy's theorem]\label{outlook:cauchy}
If a prime $p$ divides the order of a finite automorphic loop $Q$,
then $Q$ contains an element of order $p$.
\end{corollary}

\begin{proof}
In a composition series, the cosets of $Q_{i-1}$ partition $Q_i$
into sets of size $|Q_{i-1}|$. Thus $|Q|=\prod_i|Q_i/Q_{i-1}|$, so
$p$ divides the order of some factor. By Theorem~\ref{thm:main} this
factor is a group. Lift an element of order $p$ given by Cauchy's
theorem to $x\in Q_i$. The cyclic group generated by $x$
(Lemma~\ref{base:powers}) has image of order $p$, so $p\mid |x|$
and $x^{|x|/p}$ has order $p$.
\end{proof}

\subsection{From an element to a subloop}
Let $p^a$ be the largest power of $p$ dividing $|Q|$. The Sylow
existence problem~\cite[Problem~10.3]{KKPV} asks for a subloop of
order $p^a$. In the commutative case this follows from the
decomposition into odd and $2$-power parts~\cite[Theorem~3.10]{V}
and Greer's Sylow theorem for $\Gamma$-loops of odd order~\cite[Section~6]{Greer},
also stated in~\cite[Theorem~2.14]{V}.
The lifting argument above gives the required subloop when $a=1$.
For larger $a$, lifting individual elements gives no control over
the order of the subloop they generate.

\subsection{Where associativity can fail}
In a composition series of a nonassociative automorphic loop the first
nonassociative term is an extension of a group by a group. The loop
of order six in Example~\ref{base:dihedral} is already such an extension.
The $A$ row is cyclic of order three, and the first projection has
quotient of order two. The two products $(bb)c$ and $b(bc)$ have
the same image in the quotient but are distinct points of the $B$ row.
A natural next problem is to characterize the extensions for which
every change of parentheses acts trivially.

\subsection{Other loop identities}
Liebeck's identification of the finite simple nonassociative Moufang
loops with the Paige loops~\cite{Liebeck} uses the classification of
finite simple groups. An approach through the conjugates of inversion
would start with the fact that inversion still reverses products in
a Moufang loop. It would need a substitute for the equivariance
$\gamma L_x\gamma^{-1}=L_{\gamma(x)}$ for $\gamma\in H$ and $x\in Q$.
That identity is equivalent to automorphicity, so
Theorem~\ref{thm:main} excludes it in the simple nonassociative case.

\appendix

\section{The case of exponent two}\label{sec:two}

Grishkov, Kinyon and Nagy~\cite[\S3]{GKN} use the classification
of primitive groups of degree a power of two to show that the
multiplication group of a simple automorphic $2$-loop is of affine
type. That classification uses the classification of finite simple
groups. Readers content to invoke their solvability theorem can stop
at the proof of Theorem~\ref{thm:main}. We construct a vector space
directly from the loop and study the linear action of $H$ on it.

In the loop argument of this appendix $Q$ is a nontrivial finite simple automorphic loop with
$J=1$. We write $0$ for its identity $e$. By Lemma~\ref{base:inverse},
$xy=yx$ and $xx=0$ for all $x,y$. Here every displacement is trivial,
so the argument of Sections~\ref{sec:inner}--\ref{sec:coprime} gives
no information.

Translation squares still distinguish a useful set of points. The
auxiliary addition of Jedlička,
Kinyon and Vojtěchovský makes $Q$ a vector space $V$ over $\mathbb F_2$.
We show that
\[
  M=\{x\in V\mid L_x^2=1\}
\]
spans $V$ and that $ab=a+b$ for $a,b\in M$. The remaining issue is
closure of $M$ under addition. We construct a bilinear map
$d\colon V\times V\to\operatorname{End}(V)$ with
$d(a,b)=L_{a+b}^2+I$ for $a,b\in M$, where $I$ is the identity
operator. Irreducibility then reduces closure to finding one nonzero
vector killed by all the $d(a,b)$. The step from a trilinear
operation to such a vector is a result in linear algebra,
Proposition~\ref{two:kernel}. Readers interested only in this step
may begin at the three hypotheses below Lemma~\ref{two:identities}.

\subsection{The auxiliary vector space}

Put
\begin{equation*}
  A(x,y)=L_{xy}^{-1}L_xL_y,\qquad
  \theta_x=L_x^2=A(x,x),\qquad
  x+y=x\backslash\bigl((xy)\backslash x\bigr).
\end{equation*}
Both $A(x,y)$ and $\theta_x$ fix $0$, so they belong to $H$ and are loop
automorphisms. Flexibility gives $A(x,y)x=x$, and $yy=0$ gives
$A(x,y)y=(xy)\backslash x$. Applying $A(x,y)$ to $x\backslash y$ yields
\begin{equation}
  x+y=A(x,y)(x\backslash y). \label{form:E1}
\end{equation}

In exponent two, $+$ is exactly the diamond operation of Jedlička,
Kinyon and Vojtěchovský~\cite[\S6, Theorem~6.2]{JKV}. By their theorem
$(Q,+)$ is an elementary abelian group with identity $0$. Thus
$V=(Q,+)$ has order $2^n$ for some $n\ge1$. Every loop automorphism
preserves $+$ by definition, so $H$ acts linearly on $V$.

\begin{lemma}\label{two:linear}
The $H$-module $V$ is irreducible. For all $x,y\in V$ the loop product is
given by
\begin{equation}
  xy=\theta_x y+\theta_y x. \label{form:E2}
\end{equation}
\end{lemma}

\begin{proof}
For any $g\in G$ the differences $x+y$ and $gx+gy$ lie in the same
$H$-orbit. Indeed,
$u=L_{gx}^{-1}gL_x\in H$ sends $x\backslash y$ to $(gx)\backslash(gy)$.
By \eqref{form:E1} the map
\begin{equation*}
  A(gx,gy)\,u\,A(x,y)^{-1}\in H
\end{equation*}
sends $x+y$ to $gx+gy$. Thus for any $H$-invariant subspace $V_0$, the coset
relation $x\sim y$ defined by $x+y\in V_0$ is $G$-invariant. Its class at $0$
is $V_0$. By primitivity (Lemma~\ref{base:primitive}), $V_0=0$ or $V_0=V$.

To recover the product, use the automorphism $\theta_x$ to obtain
$(x(xy))\backslash x=\theta_x(y\backslash x)=x(x(y\backslash x))$.
Dividing on the left by $x$ gives $x+(xy)=x(y\backslash x)$. Apply
this with $z=xy$ in place of $x$ and $x$ in place of $y$. Then
$z+(zx)=z(x\backslash z)=zy$. As $zx=\theta_x y$ and $zy=\theta_y x$,
adding $zx$ to both sides gives \eqref{form:E2}.
\end{proof}

\subsection{An inner mapping attached to a binary line}

For distinct nonzero $a,b\in V$ the points $a,b,a+b$ form a projective
line over $\mathbb F_2$. We associate to this line an inner mapping of square
one taking $a+b$ to $ab$. The identities below remain valid when $a=b$
or one of the two points is zero.

We first attach a permutation to each edge of a triangle in $V$. Put
\begin{equation*}
  \varepsilon_{a,b}=L_aL_{a\backslash b}L_a^{-1},\qquad
  p(a,b,c)=\varepsilon_{a,b}c=a\bigl((a\backslash b)(a\backslash c)\bigr).
\end{equation*}
Conjugation by $L_a$ turns the translation taking $0$ to $a\backslash b$
into a permutation taking $a$ to $b$.

\begin{lemma}\label{two:triangle}
The map $p$ is symmetric and $G$-equivariant. For $a,b,c\in V$, the six
commutators obtained by taking two of the three edge permutations
$\varepsilon_{a,b},\varepsilon_{a,c},\varepsilon_{b,c}$ in either order are equal and have square one.
In particular, $[L_a,L_b]^2=1$ for all $a,b$.
\end{lemma}

\begin{proof}
For $g\in G$ the automorphism
$L_{ga}^{-1}gL_a$ sends $a\backslash b$ and $a\backslash c$ to
$(ga)\backslash(gb)$ and $(ga)\backslash(gc)$. Applying it to their product
gives
\begin{equation*}
  g p(a,b,c)=p(ga,gb,gc),\qquad g\varepsilon_{a,b}g^{-1}=\varepsilon_{ga,gb}.
\end{equation*}

Since $b\backslash0=b$, we have $\varepsilon_{0,b}=\varepsilon_{b,0}=L_b$. Moving $a$ to $0$ by
an element of $G$ and using the conjugation formula gives $\varepsilon_{a,b}=\varepsilon_{b,a}$.
Thus $p$ is symmetric in the first two variables, and commutativity makes it
symmetric in the last two as well. In particular $\varepsilon_{a,b}$ exchanges $a,b$
and sends $0$ to $ab$.

For any triangle with vertices $a,b,c$, put $\varepsilon_1=\varepsilon_{a,b}$, $\varepsilon_2=\varepsilon_{a,c}$,
$\varepsilon_3=\varepsilon_{b,c}$ and $q=p(a,b,c)$. Conjugation by $\varepsilon_1$ takes $\varepsilon_2$ to $\varepsilon_{b,q}$,
and conjugation by $\varepsilon_3$ takes $\varepsilon_2$ to $\varepsilon_{q,b}$, the same permutation.
Hence $[\varepsilon_1,\varepsilon_2]=[\varepsilon_3,\varepsilon_2]$, by the commutator convention of Section~\ref{sec:base}. Relabeling
the vertices gives equality of any two of these commutators with the
same second entry. Taking inverses and using $[\varepsilon_1,\varepsilon_2]^{-1}=[\varepsilon_2,\varepsilon_1]$ gives
the corresponding equality for a common first entry. Alternating these
equalities gives
\begin{equation*}
  [\varepsilon_1,\varepsilon_2]=[\varepsilon_3,\varepsilon_2]=[\varepsilon_3,\varepsilon_1]=[\varepsilon_2,\varepsilon_1]=[\varepsilon_2,\varepsilon_3]=[\varepsilon_1,\varepsilon_3].
\end{equation*}
The common commutator equals its inverse. Taking the vertices $0,a,b$
gives the assertion about translations.
\end{proof}

Define the line mapping
\[
  \sigma_{a,b}=A(a,b)A(b,a)^{-1}\in H.
\]

\begin{lemma}\label{two:line}
Let $a,b\in V$ and put $m=a+b$. Then
\[
  \sigma_{a,b}^2=1,\qquad \sigma_{a,b}=\sigma_{b,a}=\sigma_{a,m}=\sigma_{b,m},\qquad \sigma_{a,b}m=ab.
\]
For $\gamma\in H$ we have $\gamma\sigma_{a,b}\gamma^{-1}=\sigma_{\gamma a,\gamma b}$. Moreover,
\begin{equation}
  \varepsilon_{a,b}=L_{ab}\sigma_{a,b}=\sigma_{a,b}L_{a+b},\qquad \varepsilon_{a,b}(a+b)=0. \label{form:E3}
\end{equation}
In particular,
\begin{equation}
  \sigma_{a,b}a=b(a+b)=(ab)\backslash b,\qquad
  \sigma_{a,b}a=a\ \Longleftrightarrow\ \theta_a b=b. \label{form:E4}
\end{equation}
\end{lemma}

\begin{proof}
Equivariance under $H$ follows by conjugating the translations in $A(a,b)$.
Put $C=[L_a,L_b]$. Expansion gives $\sigma_{a,b}=L_{ab}^{-1}C L_{ab}$.
By Lemma~\ref{two:triangle} we have $\sigma_{a,b}^2=1$ and
$\sigma_{b,a}=\sigma_{a,b}^{-1}=\sigma_{a,b}$. In the triangle $0,a,b$ we also have
\begin{equation*}
  C=[L_a,\varepsilon_{a,b}]=L_{ab}\varepsilon_{a,b}^{-1},
\end{equation*}
since conjugation by $L_a$ takes $\varepsilon_{a,b}$ to $\varepsilon_{0,ab}$. Using $C^2=1$
we obtain $\varepsilon_{a,b}=C L_{ab}=L_{ab}\sigma_{a,b}$.

Now $a+b=b+a=A(b,a)(b\backslash a)$ by \eqref{form:E1}. Thus
\begin{equation*}
  \sigma_{a,b}(a+b)=A(a,b)(b\backslash a)
       =(ab)\backslash\bigl(a(b(b\backslash a))\bigr)=(ab)\backslash0=ab.
\end{equation*}
As $\sigma_{a,b}$ is an automorphism, it conjugates $L_{a+b}$ to $L_{ab}$.
Thus $\varepsilon_{a,b}=\sigma_{a,b}L_{a+b}$ and $\varepsilon_{a,b}m=\sigma_{a,b}0=0$.

By symmetry of $p$, $\varepsilon_{a,m}b=\varepsilon_{a,b}m=0$, and $\varepsilon_{a,m}a=m$. In the
triangle $a,b,m$ the common commutator is therefore
\begin{equation*}
  [\varepsilon_{a,m},\varepsilon_{a,b}]=\varepsilon_{m,0}\varepsilon_{a,b}^{-1}=L_m\varepsilon_{a,b}^{-1}=\sigma_{a,b},
\end{equation*}
where the last equality uses $\varepsilon_{a,b}=\sigma_{a,b}L_m$ and $\sigma_{a,b}^2=1$.
Since $a=b+m$ and $b=a+m$, permuting the vertices proves
$\sigma_{a,b}=\sigma_{a,m}=\sigma_{b,m}$. In particular,
$\sigma_{a,b}a=\sigma_{b,m}(b+m)=bm=b(a+b)$. By the definition of $b+a$, this is
$(ab)\backslash b$. It equals $a$ precisely when $(ab)a=b$, or equivalently
$\theta_a b=b$.
\end{proof}

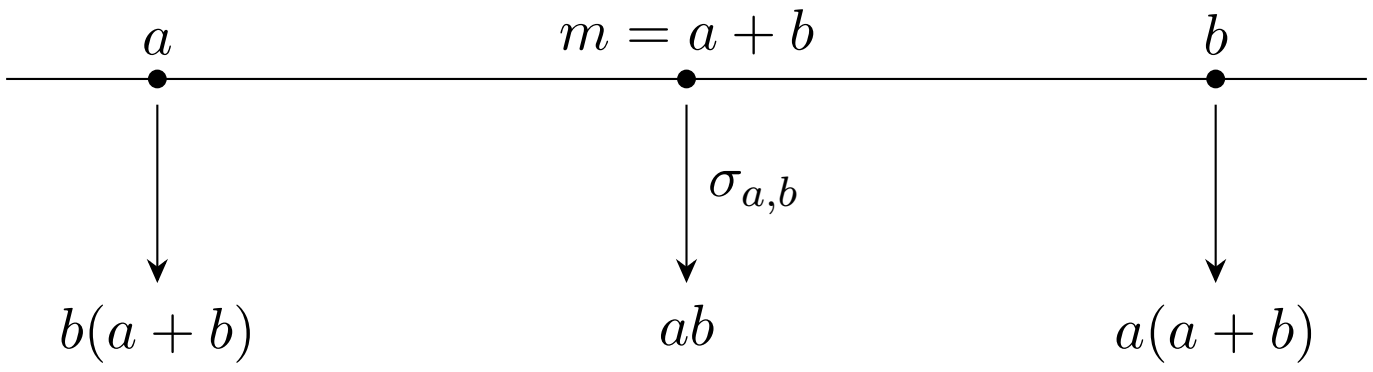
\begin{figure}[H]
\centering
\begin{tikzpicture}[x=1mm,y=1mm, every node/.style={inner sep=1pt},
 arr/.style={-{Stealth[length=1.6mm,width=1.4mm]}}]
\draw[thin] (-10,0)--(80,0);
\foreach \xx/\src/\img in {0/a/{b(a+b)},35/{m=a+b}/{ab},70/b/{a(a+b)}} {
 \fill (\xx,0) circle (.62mm);
 \node[above] at (\xx,1.2) {$\src$};
 \draw[arr] (\xx,-1.7)--(\xx,-13.5);
 \node[below] at (\xx,-14.5) {$\img$};}
\node[right] at (36,-7.5) {$\sigma_{a,b}$};
\end{tikzpicture}
\caption{The binary line through distinct nonzero $a,b$ and its
image under $\sigma_{a,b}$. The middle arrow compares the two products.}
\label{fig:line}
\end{figure}

The three nonzero vectors of a two-dimensional space over $\mathbb F_2$
make up a single projective line. Lemma~\ref{two:line} assigns the
same mapping to each of its three pairs. Figure~\ref{fig:line} records
its action. If it fixes $a$, then the square of $L_a$ fixes $b$.
This converts a question about translations into one about the action
of $H$ on vectors.

\subsection{Points with involutory translations span the space}

Recall that $M=\{a\in V\mid\theta_a=I\}$. For $a\ne0$ this is the
condition that $L_a$ have order two. We include $0$ in $M$.
The fixed-point criterion in Lemma~\ref{two:line} gives a way to find
nonzero members of $M$ by considering a Sylow subgroup of $H$.

\begin{proposition}\label{two:span}
Let $R$ be a Sylow $2$-subgroup of $H$. Every point of $V$ fixed by $R$
belongs to $M$, and $M$ spans $V$ over $\mathbb F_2$.
\end{proposition}

\begin{proof}
Let $a\in V$ be fixed by $R$. By \eqref{form:E4} the first assertion
amounts to showing that the map
\begin{equation*}
  f(y)=\sigma_{a,y}a=(ay)\backslash y
\end{equation*}
has constant value $a$. We show that the size of its image $F_a=f(V)$ is both odd and
a divisor of $|V|$.

First, $f$ is $R$-equivariant because $R$ fixes $a$, so $F_a$ is
$R$-invariant. It contains the fixed point $a=f(0)$. Suppose another
$q=f(y)\ne a$ were fixed by $R$. The stabilizer in $H$ of the ordered pair
$(a,q)$ contains $R$, so its $H$-orbit has odd size. But $\sigma_{a,y}$ has
square one and sends $a$ to $q$, hence interchanges $a,q$. Swapping the
two coordinates commutes with the diagonal $H$-action, so it would give a
fixed-point-free involution of this odd orbit. This is impossible.
Consequently $a$ is the only $R$-fixed point of $F_a$. Since the remaining
$R$-orbits have even size, $|F_a|$ is odd.

Next let $q\in F_a$. The equation $f(y)=q$ says $(ay)q=y$. Multiplication by
$a$ gives the equivalent condition
\begin{equation*}
  (L_aL_q)(L_ay)=L_ay.
\end{equation*}
Since $L_a$ is bijective, the fiber over $q$ has size
$|\operatorname{Fix}(L_aL_q)|$. Take one $y$ in this fiber and put
$\sigma=\sigma_{a,y}$. Then $L_q=\sigma L_a \sigma$ and $L_aL_q=(L_a\sigma)^2$.

To compare this square with $\theta_a$, conjugate $L_a\sigma$ by $\sigma$. With
$m=a+y$, the line identity and \eqref{form:E3} give
\begin{equation*}
  \sigma L_a=\sigma_{y,m}L_{y+m}=\varepsilon_{y,m}=L_yL_{y\backslash m}L_y^{-1}.
\end{equation*}
By \eqref{form:E1} the automorphism $A(y,m)$ sends $y\backslash m$ to $y+m=a$.
Thus $L_{y\backslash m}$ is conjugate to $L_a$, and $L_aL_q$ is conjugate
to $\theta_a$. All the nonempty fibers have the same size, giving
\begin{equation*}
  |V|=|F_a|\cdot|\operatorname{Fix}(\theta_a)|.
\end{equation*}
As $|V|$ is a power of two and $|F_a|$ is odd, $F_a=\{a\}$. Hence
$\theta_a=I$ by \eqref{form:E4}.

The action of $R$ on $V\setminus\{0\}$ has a fixed point, since this set
has odd size. Thus $M$ contains a nonzero vector. The identity
$\gamma\theta_a \gamma^{-1}=\theta_{\gamma a}$ for $\gamma\in H$ shows that $M$ and its span
are $H$-invariant. Lemma~\ref{two:linear} gives
$\langle M\rangle_{\mathbb F_2}=V$.
\end{proof}

\subsection{From spanning to closure}

For $a,b\in M$ we know $ab=a+b$ by \eqref{form:E2}. The obstacle to
$a+b\in M$ is the operator $\theta_{a+b}+I$. Its kernel consists of
the points fixed by $L_{a+b}^2$. Since $H$ permutes these kernels,
one nonzero vector common to them all will suffice by irreducibility.

To find such a vector we first express $\theta_{a+b}+I$ as a sum
$d(a,b)=D(a,b)+D(b,a)$, where $D(a,b)x$ is trilinear. This lets us
use repeated arguments to force products of operators to vanish. The
first such product, \eqref{form:E8}, comes from a fixed point of
$A(x,z)$. We establish the required fixed point now, before passing
to the linear operators.

\begin{lemma}\label{two:commute}
For $x\in M$ and $y,z\in V$,
\begin{equation}
  [L_x,L_{\theta_y x}]=1,\qquad A(x,z)(\theta_y x)=\theta_y x. \label{form:E5}
\end{equation}
\end{lemma}

\begin{proof}
The first equality implies the second. Indeed, with $q=\theta_y x$,
commutation gives $x(zq)=x(qz)=q(xz)=(xz)q$, which says $A(x,z)q=q$.

Consider the conjugates
\begin{equation*}
  r_i=L_y^iL_xL_y^{-i}\qquad(i\in\mathbb Z).
\end{equation*}
Each $r_i$ has square one. By Lemma~\ref{two:triangle}, the product
$r_0r_1=[L_x,L_y]$ also has square one, so $r_0$ commutes with $r_1$.
Conjugating by powers of $L_y$ shows that consecutive $r_i$ commute.
Since $L_y^2=\theta_y\in H$ and $r_2=L_{\theta_y x}$, we
must prove that $r_0$ and $r_2$ commute.

Put $\sigma=\sigma_{x,y}$. By \eqref{form:E4} it fixes $x$ and therefore commutes with $L_x$.
Lemma~\ref{two:line} gives $\sigma_{x,x+y}=\sigma$. Conjugating this equality by $\sigma$
and using $\sigma(x+y)=xy$ gives $\sigma_{x,xy}=\sigma$. By the definition of $\varepsilon$ and
\eqref{form:E3},
\begin{equation*}
  L_xL_yL_x=\varepsilon_{x,xy}=L_{x(xy)}\sigma=L_y\sigma.
\end{equation*}
Thus $r_{-1}r_0=L_y^{-1}L_xL_yL_x=\sigma$. We also have
\begin{equation*}
  \sigma y=x+xy,\qquad \sigma(xy)=x+y.
\end{equation*}
The first identity uses linearity and $\sigma x=x$, and the second uses
$\sigma^2=1$. By \eqref{form:E2}, $\theta_y x=y+xy$, which is consequently fixed by $\sigma$.
Hence $\sigma$ commutes with $r_2$. Conjugating by $L_y$ gives
\begin{equation*}
  [r_0r_1,r_3]=1.
\end{equation*}

To obtain a second commutation relation, consider the translations by
$yx$ and $y(\theta_y x)$. Their factorizations involve the same inner
mapping. Indeed, $\eta=A(y,x)$ fixes $y$, and it fixes $x$ since
$\eta x=(yx)\backslash y=x$ by $x\in M$. Thus $\eta$ commutes with $L_y,L_x$ and
every $r_i$. Conjugating $\eta$ by $L_y^2=\theta_y$ shows
$\eta=A(y,\theta_y x)$, since $\theta_y$ fixes $y$. We obtain
\begin{equation*}
  L_{yx}=L_yL_x\eta^{-1},\qquad L_{y(\theta_y x)}=L_y r_2 \eta^{-1}.
\end{equation*}
Their commutator has square one by Lemma~\ref{two:triangle}. The factor $\eta^{-1}$
cancels in the commutator, and
\begin{equation*}
  L_y^{-1}[L_yL_x,L_y r_2]L_y
   =L_x(L_y r_2L_y^{-1})(L_yL_xL_y^{-1})r_2
   =r_0r_3r_1r_2.
\end{equation*}

Now $r_0r_3r_1$ has square one. Conjugating it by $r_0$ gives
$r_3(r_1r_0)$, a product of commuting permutations of square one since
$r_1r_0=r_0r_1$ and $[r_0r_1,r_3]=1$. Thus $r_0r_3r_1$, $r_2$ and their product all
have square one, so $r_0r_3r_1$ commutes with $r_2$. As $r_2$ commutes
with both its neighbors $r_3,r_1$, it commutes with $r_0$. This proves
\eqref{form:E5}.
\end{proof}

\subsection{From translations to a trilinear operation}

For $a,b\in M$, \eqref{form:E2} gives $ab=a+b$. To decide whether $a+b$
also belongs to $M$, we must show that $\theta_{a+b}+I=0$.
Our aim is to express this obstruction as a bilinear function of $a,b$,
hence a quadratic expression in the pair. Evaluating it on a third
vector will give a trilinear operation. We start by factoring
$\theta_{a+b}$ into two inner mappings.
Since $(ab)b=a$ and $(ab)a=b$, both $A(a,b)$ and $A(b,a)$ fix $a$ and $b$.
They thus fix $a+b$ and commute with $L_{a+b}$. Using $L_a^2=L_b^2=1$ we get
\begin{equation}
\begin{aligned}
  A(a,b)^{-1}
    &=L_bL_aL_{a+b}=A(b,a)\theta_{a+b},\\
  \theta_{a+b}&=A(a,b)^{-1}A(b,a)^{-1}.
\end{aligned} \label{form:E6}
\end{equation}
For the second line interchange $a,b$ in the first and multiply on the
left by $A(a,b)^{-1}$.

We regard $A(a,b)^{-1}+I$ as an endomorphism of $V$. The next lemma
allows us to vary $a,b$ linearly, even though their original domain $M$
is only known to be a spanning set.

\begin{lemma}\label{two:extension}
There is a unique trilinear operation $(a,b,x)\mapsto D(a,b)x$ on $V$
such that
\begin{equation}
  D(a,b)x=A(a,b)^{-1}x+x=(\theta_{a+x}+I)b
  \qquad(a,b,x\in M). \label{form:E7}
\end{equation}
It is $H$-equivariant and satisfies $D(a,b)x=D(x,b)a$ for all $a,b,x\in V$.
\end{lemma}

\begin{proof}
First take $a,b,x\in M$. We evaluate $A(b,a)L_{a+b}x=L_bL_ax$ in two ways.
Using \eqref{form:E2} and \eqref{form:E6}, we find
\begin{equation*}
\begin{aligned}
  A(b,a)L_{a+b}x
    &= A(b,a)(\theta_{a+b}x+a+b)=A(a,b)^{-1}x+a+b,\\
  L_bL_ax &= b(a+x)=a+x+\theta_{a+x}b .
\end{aligned}
\end{equation*}
Canceling $a$ on each side and adding $b+x$ gives the equality of the
two expressions on the right of \eqref{form:E7}.

The expression $A(a,b)^{-1}x+x$ respects every linear relation among the
$x$ in $M$. The other expression respects every linear relation among the
$b$ in $M$, and is symmetric in $a,x$. In particular, if $\sum_i a_i=0$
with $a_i\in M$, then for $b,x\in M$ we have
\[
  \sum_i(\theta_{a_i+x}+I)b=(A(x,b)^{-1}+I)\sum_i a_i=0 .
\]
Thus the prescribed values respect linear relations in each variable
separately.

By Proposition~\ref{two:span}, we may choose a basis of $V$ contained in
$M$. Extend the values on basis triples by trilinearity. Replacing each
argument of a triple in $M^3$ in turn by its basis expansion shows that
the extension agrees with \eqref{form:E7} on all of $M^3$. The basis values
also show uniqueness. Symmetry in $a,x$ extends by trilinearity. For
$\gamma\in H$, we have $\gamma M=M$ and $\gamma A(a,b)\gamma^{-1}=A(\gamma a,\gamma b)$. Uniqueness thus
gives $D(\gamma a,\gamma b)=\gamma D(a,b)\gamma^{-1}$ on $V$.
\end{proof}

For later use, the first equality in \eqref{form:E7} holds for $a,b\in M$
and any $x\in V$, and the formula $D(a,b)x=(\theta_{a+x}+I)b$ holds for
$a,x\in M$ and any $b\in V$. Both follow by linearity in the free variable.
Put
\[
  d(a,b)=D(a,b)+D(b,a).
\]

\begin{lemma}\label{two:identities}
For $a,b\in V$ we have $D(a,b)a=0$. For $a\in M$ we have $D(a,a)=0$ and,
for arbitrary $b,c\in V$,
\begin{equation}
  D(a,b)D(c,a)=0. \label{form:E8}
\end{equation}
If $a,b\in M$, then $I+D(a,b)$ and $I+d(a,b)$ belong to $H$, and
\begin{equation}
  \theta_{a+b}=(I+D(a,b))(I+D(b,a))=I+d(a,b). \label{form:E9}
\end{equation}
Finally,
\begin{equation}
  d(a,b)x=D(a,x)b\qquad(a,b,x\in V). \label{form:E10}
\end{equation}
\end{lemma}

\begin{proof}
For $a\in M$ and any $b\in V$ we have $D(a,b)a=(\theta_0+I)b=0$.
The cross terms in $D(a+c,b)(a+c)$ cancel by symmetry in $a,c$.
Thus $D(a,b)a=0$ for arbitrary $a,b$, since $M$ spans $V$.
For $a\in M$ we also have $D(a,a)=0$ because $A(a,a)=\theta_a=I$.

To prove \eqref{form:E8}, fix $a\in M$. By trilinearity in $b,c,x$ it
suffices to evaluate the product at $x$ for $b,c,x\in M$. We have
$D(c,a)x=\theta_{c+x}a+a$. Both summands are fixed by $A(a,b)$, the first
by Lemma~\ref{two:commute} and the second by flexibility. Hence
$D(a,b)=A(a,b)^{-1}+I$ annihilates their sum.

For $a,b\in M$, $I+D(a,b)=A(a,b)^{-1}\in H$. Combining \eqref{form:E6}
with \eqref{form:E8} gives \eqref{form:E9}, so also $I+d(a,b)\in H$.
Interchanging $x$ and $b$ in \eqref{form:E7} gives
$D(a,x)b=(\theta_{a+b}+I)x=d(a,b)x$ on $M^3$. The outer expressions
are trilinear, so their equality extends to $V^3$, proving \eqref{form:E10}.
\end{proof}

\subsection{An abstract common kernel criterion}

We now set the loop aside. Proposition~\ref{two:kernel} will give a
nonzero vector killed by every $d(a,b)$. The conditions we use here
and in the final step correspond to \lean{Palomar.Ternary.Laws} in Lean.

Let $V$ be a nonzero finite-dimensional vector space over $\mathbb F_2$,
let $M$ be a spanning subset, and let $(a,b,x)\mapsto D(a,b)x$ be a
trilinear operation on $V$. Write $d(a,b)=D(a,b)+D(b,a)$. Assume
\begin{enumerate}
\item[(i)] For all $a,b,x\in V$,
\[
 D(a,b)x=D(x,b)a,\qquad D(a,b)a=0,\qquad d(a,b)x=D(a,x)b .
\]
\item[(ii)] If $a\in M$, then $D(a,a)=0$ and
$D(a,b)D(c,a)=0$ for every $b,c\in V$.
\item[(iii)] For $a,b\in M$, the map $T=I+D(a,b)$ sends $M$ into $M$
and preserves the operation, so
\[
  D(Tx,Ty)Tz=T D(x,y)z\qquad(x,y,z\in V).
\]
\end{enumerate}
We will verify these three conditions for the loop after proving
Proposition~\ref{two:kernel}.

\subsection{How to find a common kernel}
A finite commuting family of square-zero operators on a nonzero space
has a nonzero common kernel. To see this, take a nonzero vector $v$
in the kernels of the first few operators and let $T$ be the next one.
If $Tv=0$, retain $v$. Otherwise $Tv$ is nonzero, still lies in the
earlier kernels by commutation, and is killed by $T$ since $T^2=0$.

We want to apply this observation to the $d(a,b)$ with $a,b\in M$.
Lemma~\ref{two:products} will give $d(a,b)^2=0$, but we do not yet
know that these operators commute. For endomorphisms write
$[F,T]=FT-TF=FT+TF$, since we are in characteristic two. Put
\[
  E(a,b,c,q)=[d(a,b),d(c,q)]\qquad(a,b,c,q\in V).
\]
We shall show that every $E$ commutes with every $d(f,g)$
(Lemma~\ref{two:central}). Then the $E$ commute with one another,
since each is a sum of products of two $d$ operators. For entries in
$M$ we shall also prove $E^2=0$. The $E$ with entries in $M$ will
therefore have a nonzero common kernel invariant under every $d(f,g)$.
On it the $d(a,b)$ with $a,b\in M$ commute by the definition of $E$.
Applying the observation again gives the desired vector
(Proposition~\ref{two:kernel}).

\subsection{Vanishing products and derivations}

We first strengthen (ii). By (ii) and (iii), both $I+D(a,b)$ and
\[
 I+d(a,b)=(I+D(a,b))(I+D(b,a))
\]
preserve $M$ and the trilinear operation whenever $a,b\in M$.
Here preservation means that images of members of $M$ belong to $M$.

\begin{lemma}\label{two:products}
If $a\in M$, then the product of any two operators $D$ with common
argument $a$ vanishes. Explicitly, for $\mu,\nu\in V$,
\begin{equation*}
  D(a,\mu)D(\nu,a)=D(a,\mu)D(a,\nu)=D(\mu,a)D(a,\nu)=D(\mu,a)D(\nu,a)=0.
\end{equation*}
\end{lemma}

\begin{proof}
The first product vanishes by (ii). For the second we determine how a
value of $D$ can be added to each of its arguments within $M$.

Take $a,b,c\in M$ and put $\delta=D(a,b)c$. By symmetry and (i),
\begin{equation*}
  \delta=D(c,b)a=d(a,c)b.
\end{equation*}
Thus $a+\delta,b+\delta,c+\delta$ belong to $M$. They are the images of $a,b,c$ under
$I+D(c,b)$, $I+d(a,c)$ and $I+D(a,b)$, respectively. For every $\nu$,
(i) and (ii) give
\begin{equation*}
  d(b,\delta)\nu=D(b,\nu)D(a,b)c=0.
\end{equation*}
Since $D(b+\delta,b+\delta)=D(b,b)=0$, expansion gives $D(\delta,\delta)=d(b,\delta)=0$.
Expanding $D(a+\delta,a+\delta)=0$ now gives $d(a,\delta)=0$. This last identity,
$d(a,D(a,b)c)=0$, is linear in $b,c$ separately, so it holds for
arbitrary $b,c$ when $a\in M$. By (i),
\begin{equation}
  D(a,\nu)D(a,b)c=d(a,D(a,b)c)\nu=0. \label{form:E11}
\end{equation}

For the two remaining products fix $a,b\in M$ and set $F=D(a,b)$.
Suppose $Fx=0$ and $F D(x,\nu)=D(x,\nu)F=0$ for all $\nu$. Since
$(I+F)x=x$, condition (iii) gives
\begin{equation*}
  D(x,\nu+F\nu)(I+F)=(I+F)D(x,\nu).
\end{equation*}
The factors $I+F$ can be dropped on both sides by the assumed
vanishings, applied also with $\nu+F\nu$ in place of $\nu$.
Hence $D(x,F\nu)=0$. By (i), $d(x,v)F\nu=D(x,F\nu)v=0$ for all $v,\nu$.
Since $D(x,v)F=0$ by hypothesis, we conclude $D(v,x)F=0$.

Apply this observation first to $x=a$. Here $Fa=0$ and \eqref{form:E11} gives
both vanishing products. Hence $D(v,a)D(a,b)=0$, which extends to every
$b$ by linearity. This proves the third product. Next take $x=b$.
We have $Fb=D(b,b)a=0$. The product $D(b,\nu)F$ vanishes by (ii), and
$F D(b,\nu)$ vanishes by the third product. Thus $D(v,b)D(a,b)=0$,
which extends to arbitrary $a$. Relabeling the shared entry gives the
fourth product.
\end{proof}

In particular $d(a,b)^2=0$ if either argument belongs to $M$.
We now need to control commutators of two such operators even when
the pairs have no argument in common. For $a,b\in M$ we expand
condition (iii) for $I+D(a,b)$ and use Lemma~\ref{two:products}
to eliminate the higher-degree terms. The resulting derivation law
extends to all $a,b\in V$ by bilinearity.

\begin{lemma}\label{two:derivation}
Every $D(a,b)$ is a derivation of the trilinear operation. Equivalently,
for $a,b,x,y\in V$,
\begin{equation}
  [D(a,b),D(x,y)]
     =D(D(a,b)x,y)+D(x,D(a,b)y). \label{form:E12}
\end{equation}
\end{lemma}

\begin{proof}
With $F=D(a,b)$, evaluating \eqref{form:E12} at $z$ gives the derivation law
\begin{equation*}
  F(D(x,y)z)=D(Fx,y)z+D(x,Fy)z+D(x,y)Fz.
\end{equation*}
By multilinearity it suffices to take $a,b,x,y\in M$. Put $\delta=Fx$.
Lemma~\ref{two:products} gives $d(b,\nu)F=0$, so
$D(b,\delta)\nu=d(b,\nu)\delta=0$ for every $\nu$. Also $d(b,\delta)=0$ since
$d(b,\delta)\nu=D(b,\nu)D(a,b)x=0$ by (ii). Thus $D(\delta,b)=0$ and
$D(a+\delta,b)=F$.

We have $a+\delta=(I+D(x,b))a\in M$. Applying Lemma~\ref{two:products}
first with $F=D(a+\delta,b)$ and then with $F=D(a,b)$ yields
\begin{equation*}
  D(a+\delta,\nu)F=D(\nu,a+\delta)F=0,\qquad
  D(a,\nu)F=D(\nu,a)F=0.
\end{equation*}
Subtracting gives $D(\delta,\nu)F=D(\nu,\delta)F=0$. Hence
$D(\delta,Fy)\nu=d(\delta,\nu)Fy=0$ by (i). Repeating with $Fy$ in place of $\delta$
also gives $D(x,Fy)F=0$. In summary,
\begin{equation*}
  D(Fx,Fy)=0,\qquad D(Fx,y)F=D(x,Fy)F=0.
\end{equation*}
Now expand (iii) in the form
\begin{equation*}
  D(x+Fx,y+Fy)(I+F)=(I+F)D(x,y).
\end{equation*}
After canceling $D(x,y)$ the remaining terms give exactly \eqref{form:E12}.
\end{proof}

There is a Lie triple system here. Set $[a,b,x]=d(a,b)x$.
The first two slots are alternating since $d(a,a)=0$. The cyclic
sum is zero, since (i) gives
\[
 [a,b,x]+[b,x,a]+[x,a,b]
 = D(a,b)x+D(b,a)x+D(b,a)x+D(a,b)x=0.
\]
Finally, each $d(a,b)$ is a derivation of this triple product by
Lemma~\ref{two:derivation}. These are the Lie triple system identities.
What we need beyond them is a strong symmetry of the commutators
of these derivations.

\subsection{Centrality of the commutators}

Applying the derivation law of Lemma~\ref{two:derivation} to the
four terms in the expansion of
$[d(a,b),d(c,q)]$ gives
\begin{equation}
  E(a,b,c,q)=d(d(a,b)c,q)+d(d(a,b)q,c). \label{form:E13}
\end{equation}
For $c,q\in M$ each summand has square zero. Their sum will also
have square zero if it commutes with both summands. We prove the
stronger assertion that $E$ commutes with every $d(f,g)$. The key
is that the value of $E$ is independent of how we pair its four
arguments. This permits cancellation in triples of commutators.

\begin{lemma}\label{two:central}
The map $E$ is symmetric in all four arguments, and
\begin{equation}
  [E(a,b,c,q),d(f,g)]=0\qquad(a,b,c,q,f,g\in V). \label{form:E14}
\end{equation}
\end{lemma}

\begin{proof}
The definition makes $E$ symmetric within each pair $a,b$ and $c,q$.
To see the symmetry across the pairs, collect the terms of \eqref{form:E13} in which
$d(a,b)$ acts in the first argument of $D$. Write
\begin{equation*}
  \Phi(a,b,c,q)=D(d(a,b)c,q)+D(d(a,b)q,c).
\end{equation*}
Compute $[D(a,c),D(b,q)]$ in both orders using \eqref{form:E12}, and use (i)
to rewrite each inner value of $D$. As the bracket is symmetric in
characteristic two, this gives
\begin{equation*}
  D(d(a,b)c,q)+D(b,d(a,q)c)
    =D(d(a,b)q,c)+D(a,d(b,c)q).
\end{equation*}
Thus $\Phi(a,b,c,q)=D(b,d(a,q)c)+D(a,d(b,c)q)$. Using this formula twice,
we obtain
\begin{equation*}
\begin{aligned}
  \Phi(a,c,q,b)&=D(c,d(a,b)q)+D(a,d(c,q)b),\\
  \Phi(a,q,c,b)&=D(q,d(a,b)c)+D(a,d(q,c)b).
\end{aligned}
\end{equation*}
The last terms cancel on addition, leaving exactly the terms in \eqref{form:E13}
in which $d(a,b)$ acts in the second argument of $D$. Since $\Phi$ is
symmetric in its last two entries, we have
\begin{equation*}
  E(a,b,c,q)=\Phi(a,b,c,q)+\Phi(a,c,b,q)+\Phi(a,q,b,c).
\end{equation*}
The sum on the right is unchanged by any permutation of $b,c,q$.
Together with the symmetry in $a,b$ this proves full symmetry of $E$.

To prove \eqref{form:E14}, assign arbitrary vectors to six labeled
positions, allowing repetitions. For two distinct positions $i,j$ put
\[
  W_{ij}=[E(a,b,k,l),d(i,j)],
\]
where $a,b,k,l$ are the remaining positions and each label also denotes
the vector occupying that position. Full symmetry makes $W_{ij}$
independent of the order of $a,b,k,l$.

Fix $j$. Choose any three of the other five positions $k,l,m$ and call the
two remaining positions $a,b$. We claim that
\begin{equation*}
  W_{mj}+W_{lj}+W_{kj}=0.
\end{equation*}
Indeed, by \eqref{form:E13},
\begin{equation*}
\begin{aligned}
  W_{mj}&=[E(a,b,k,l),d(m,j)]\\
        &=E(d(a,b)k,l,m,j)+E(d(a,b)l,k,m,j).
\end{aligned}
\end{equation*}
Add the two cyclic variants in $k,l,m$. Each possible argument
$d(a,b)k$, $d(a,b)l$ or $d(a,b)m$ occurs twice, with the other entries
permuted. Symmetry of $E$ gives cancellation in each pair.

To compare $W_{ij}$ and $W_{i'j}$ for $i,i'\ne j$, choose two further
positions distinct from $i,i',j$. Use the three-term relation for these
same two positions together with $i$, and then with $i'$. Subtracting
shows $W_{ij}=W_{i'j}$. Thus the five operators are equal. Write $W$ for
their common value. The three-term relation gives $3W=0$, and
$3W=W$ in characteristic two. Hence $W=0$, proving \eqref{form:E14}.
\end{proof}

\subsection{The common kernel}

\begin{proposition}[Common kernel criterion]\label{two:kernel}
Let $V$ be a nonzero finite-dimensional $\mathbb F_2$-space, $M$ a
spanning subset, and $(a,b,x)\mapsto D(a,b)x$ a trilinear operation
on $V$. Write $d(a,b)=D(a,b)+D(b,a)$. Assume the following three
conditions.
\begin{enumerate}
\item[\textup{(i)}] For all $a,b,x\in V$,
\[
 D(a,b)x=D(x,b)a,\qquad D(a,b)a=0,\qquad d(a,b)x=D(a,x)b .
\]
\item[\textup{(ii)}] For $a\in M$ and $b,c\in V$ we have
$D(a,a)=0$ and $D(a,b)D(c,a)=0$.
\item[\textup{(iii)}] For $a,b\in M$, the map $I+D(a,b)$ preserves $M$
and the trilinear operation.
\end{enumerate}
Then the operators $d(a,b)$ have a nonzero common kernel,
\[
 U=\bigcap_{a,b\in V}\ker d(a,b)\ne0 .
\]
\end{proposition}

\begin{proof}
For $c,q\in M$ the two summands in \eqref{form:E13} have square zero
by Lemma~\ref{two:products}. Their sum $E(a,b,c,q)$ commutes with each
by \eqref{form:E14}, so the summands commute with one another. Hence
$E(a,b,c,q)^2=0$ in characteristic two. Any two $E$ operators commute,
since each centralizes both factors of the commutator defining the other.

Apply the common kernel argument to the $E$ operators with entries
in $M$. It gives
\[
  V_1=\bigcap_{a,b,c,q\in M}\ker E(a,b,c,q)\ne0.
\]
Equation~\eqref{form:E14} makes $V_1$ invariant under every $d(a,b)$.
On $V_1$ the operators $d(a,b)$ with $a,b\in M$ commute by the
definition of $E$, and each has square zero. Applying the argument
again gives a nonzero vector in $V_1$ killed by all these operators.
As $M$ spans $V$, bilinearity puts this vector in $U$.
\end{proof}

\subsection{Return to the loop}
For the loop we take the auxiliary space $V$, the subset
$M=\{a\mid L_a^2=1\}$ and the operation of Lemma~\ref{two:extension}.
Proposition~\ref{two:span} gives spanning. The symmetry in Lemma~\ref{two:extension}, together with Lemma~\ref{two:identities},
gives (i) and (ii). For $a,b\in M$ the map $I+D(a,b)=A(a,b)^{-1}$
belongs to $H$. It preserves $M$ and the operation by equivariance,
which is (iii).

To turn the common kernel into a statement about the loop, we need
one more implication. It follows directly from
$\theta_{a+b}=I+d(a,b)$ in \eqref{form:E9}.
\[
 \textup{(iv)}\qquad a,b\in M,\quad d(a,b)=0\quad\Longrightarrow\quad a+b\in M .
\]

\begin{proposition}\label{two:exponent}
Let $Q$ be a nontrivial finite simple automorphic loop. If $J=1$, then
$Q$ is the group of order two.
\end{proposition}

\begin{proof}
By Lemma~\ref{two:extension} we have
$\gamma d(a,b)\gamma^{-1}=d(\gamma a,\gamma b)$ for every $\gamma\in H$. Thus the common kernel $U$
in Proposition~\ref{two:kernel} is a nonzero $H$-invariant subspace of $V$.
Irreducibility (Lemma~\ref{two:linear}) gives $U=V$. Hence $d(a,b)=0$
for all $a,b\in V$. By (iv), $M$ is closed under addition.
It contains $0$ and spans $V$ by Proposition~\ref{two:span}, so $M=V$.
Equation \eqref{form:E2} now gives $xy=x+y$ for all $x,y$. If $|Q|>2$,
a one-dimensional subspace would be a proper nonzero normal subgroup
of this elementary abelian group, contrary to simplicity.
\end{proof}

\clearpage
\raggedbottom
\section{The formal proof}\label{sec:lean}

\begin{center}
\url{https://github.com/TaifengYi/Finite-Simple-Automorphic-Loops}
\end{center}

\subsection{Statement and scope}
The \href{https://palomar-registry.org/entry.html?id=PALOMAR-2026-12-19-000073&version=2}{Palomar registry} records this Lean proof under entry
\lean{PALOMAR-2026-12-19-000073} (v2).
In \href{https://github.com/TaifengYi/Finite-Simple-Automorphic-Loops/blob/main/Solution.lean}{\lean{Solution.lean}}, Theorem~\ref{thm:main} is named
\begin{center}
\lean{Palomar.finite_simple_automorphic_loop_is_group}
\end{center}
On a finite type the hypotheses give a two-sided identity, bijective
translations, preservation of products by the identity stabilizer and
simplicity. Simplicity means that the only subloops invariant under the
stabilizer are the identity subloop and the entire loop. Subloops are
closed under multiplication and both divisions. The proof applies
\lean{Palomar.kinyon} in \href{https://github.com/TaifengYi/Finite-Simple-Automorphic-Loops/blob/main/Palomar/Main.lean}{\lean{Palomar/Main.lean}}
to obtain a group with the original multiplication and identity.

\subsection{Following the argument}
The index in \href{https://github.com/TaifengYi/Finite-Simple-Automorphic-Loops/blob/main/docs/DECLARATIONS.md}{\lean{docs/DECLARATIONS.md}}
links numbered results to Lean declarations and notes differences in proof order.
In Lemma~\ref{squares:transport}, part~(a) follows the orbit of a right
translation and part~(b) expresses that action in coordinates at $z$. The corresponding results are
\lean{Loop.right_orbit} and \lean{Loop.displacement_shift_sq}.
The file \href{https://github.com/TaifengYi/Finite-Simple-Automorphic-Loops/blob/main/docs/SECTION6.md}{\lean{docs/SECTION6.md}} gives Lean statements and proofs
for every numbered result in Section~\ref{sec:square}. It identifies $s=R_{u(c)}R_c^{-1}$ with $uP_{cb}$ and extends the orbit formula
to integer powers.

After \lean{import Solution}, inspect the result used in Lemma~\ref{squares:odd} with
\begin{center}
\texttt{\#check }\lean{Palomar.Loop.shift_difference_odd}
\end{center}
The conclusion is that $t\alpha_z^{-1}t\alpha_z$ has odd order.
This library result assumes noncommutativity. Under the hypotheses
of the lemma a nonidentity involution $c$ exists and $P_c\ne1$ by
Lemma~\ref{base:labels}, so $L_c\ne R_c$.
The proof of \lean{Loop.shift_odd_of_nontrivial_inversion} in
\href{https://github.com/TaifengYi/Finite-Simple-Automorphic-Loops/blob/main/docs/SECTION6.md}{\lean{docs/SECTION6.md}} makes this deduction explicitly.

\subsection{Additional checks}
The calculations in Example~\ref{base:A5} and the fixed subloop
argument of Lemma~\ref{inner:fixed} are in \href{https://github.com/TaifengYi/Finite-Simple-Automorphic-Loops/blob/main/docs/EXAMPLES.md}{\lean{docs/EXAMPLES.md}}.
The file \href{https://github.com/TaifengYi/Finite-Simple-Automorphic-Loops/blob/main/docs/DIHEDRAL.md}{\lean{docs/DIHEDRAL.md}} verifies Example~\ref{base:dihedral}
and the order-$16$ counterexample following Lemma~\ref{squares:odd}
using the same definitions of the displacements and $\alpha_z$ as
the main proof. The proofs of Corollaries~\ref{intro:lagrange}
and~\ref{outlook:cauchy} in \href{https://github.com/TaifengYi/Finite-Simple-Automorphic-Loops/blob/main/docs/CONSEQUENCES.md}{\lean{docs/CONSEQUENCES.md}} apply
Theorem~\ref{thm:main} by induction on the order of the loop.
After building \lean{Solution}, run
\begin{center}
\verb|python3 scripts/check_index.py --lean|
\end{center}
This checks the declaration index and the separate Lean proofs.
Theorem~\ref{thm:main} is independent of these checks.

\subsection{Group theory inputs}
The module \lean{Even} proves the even-order case using Baer--Suzuki.
The module \lean{Assembly} isolates the two odd-order inputs,
Glauberman's $Z^*$-theorem and the Feit--Thompson theorem.
The proofs of these three results were adapted from~\cite{CFSG}.
The index gives their locations under \lean{vendor/CFSG/}.
The proof uses neither the classification theorem nor the separate
module \lean{Supplement.lean}, which formalizes selected parts of the
local descent argument in~\cite{Y}.

\clearpage
\subsection{Checking the Lean proof}\label{sec:check}
The main branch uses Lean~4.37.0. The repository pins the compiler in
\lean{lean-toolchain} and the dependencies in \lean{lake-manifest.json}.
We also checked the same sources with Lean~4.37.0-rc2, the compiler
specified by Mathlib at revision \lean{6111d4cc08ee}.

\subsubsection*{Build and axiom check}
With \href{https://lean-lang.org/install/}{Elan} and Git installed,
run the following commands in a POSIX shell at the project root.
The first build downloads dependencies and may take considerable time.
\begingroup\small
\begin{verbatim}
lake build Solution
lake env lean --stdin <<'LEAN'
import Solution
#check Palomar.finite_simple_automorphic_loop_is_group
#print axioms Palomar.finite_simple_automorphic_loop_is_group
LEAN
\end{verbatim}
\endgroup
The first query displays the statement of Theorem~\ref{thm:main}.
The second reports only \lean{propext}, \lean{Classical.choice} and
\lean{Quot.sound}, the usual Lean axioms of propositional extensionality,
classical choice and quotient soundness.

\subsubsection*{Independent comparison}
The file \lean{Challenge.lean} states the problem using only Mathlib.
It contains one deliberate \lean{sorry} in place of the proof, so that
the statement can be compiled independently. No proof module imports
that file. To check the library, the isolation of the statement and the
kernel replays, run
\begingroup\small
\begin{verbatim}
python3 scripts/verify.py --supplement
python3 scripts/check_statement.py
lake comparator --paranoid
\end{verbatim}
\endgroup
The first two commands require Python~3.11 or later. The last requires
Linux with Bubblewrap and working unprivileged user namespaces.
Comparator checks equality of the two theorem statements, verifies the
axiom restriction and replays the proof. The recorded checks and export
digests are described in \href{https://github.com/TaifengYi/Finite-Simple-Automorphic-Loops/blob/main/docs/VERIFICATION.md}{\lean{docs/VERIFICATION.md}}. The SHA-256 digest
of the Lean sources computed by \lean{scripts/verify.py} is
\begin{center}
\small\lean{8dc5d4280a6dd4d7086255f6d01d8de0684abb41c18a7313165dd4aa62f3a325}
\end{center}


\clearpage
\begin{thebibliography}{99}

\bibitem{Albert}
A.~A. Albert,
\href{https://doi.org/10.1090/S0002-9947-1943-0009962-7}{\emph{Quasigroups. I}},
Trans. Amer. Math. Soc. \textbf{54} (1943), 507--519.

\bibitem{AL}
J.~L. Alperin and R.~Lyons,
\href{https://doi.org/10.1016/0021-8693(71)90086-x}{\emph{On conjugacy classes of $p$-elements}},
J. Algebra \textbf{19} (1971), 536--537.

\bibitem{CFSG}
AxiomMath, \emph{Classification of finite simple groups in Lean}, revision
\href{https://github.com/AxiomMath/CFSG/tree/b74053fde8c09f763d5537cedc5270ef8a8676b0}{\texttt{b74053fde8c0}}.\\
\url{https://github.com/AxiomMath/CFSG}\\
Includes contributions from T.~Nie and the Qiuzhen-CFSG project, revision
\href{https://github.com/Qiuzhen-CFSG/CFSG/tree/96b2a02085dc678f3e0a97b334c31ada599c55fd}{\texttt{96b2a02085dc}}.\\
\url{https://github.com/Qiuzhen-CFSG/CFSG}

\bibitem{Baer}
R.~Baer,
\href{https://doi.org/10.1007/BF02547953}{\emph{Engelsche Elemente Noetherscher Gruppen}},
Math. Ann. \textbf{133} (1957), 256--270.

\bibitem{BP}
R.~H. Bruck and L.~J. Paige,
\href{https://doi.org/10.2307/1969612}{\emph{Loops whose inner mappings are automorphisms}},
Ann. of Math. (2) \textbf{63} (1956), 308--323.

\bibitem{CKRV}
O.~Chein, M.~K. Kinyon, A.~Rajah and P.~Vojtěchovský,
\href{https://doi.org/10.1007/BF03322722}{\emph{Loops and the Lagrange property}},
Results Math. \textbf{43} (2003), 74--78.

\bibitem{Csorgo}
P.~Csörgő,
\href{https://doi.org/10.1216/RMJ-2015-45-4-1101}{\emph{All finite automorphic loops have the elementwise Lagrange property}},
Rocky Mountain J. Math. \textbf{45} (2015), 1101--1105.

\bibitem{Lean}
L.~de Moura and S.~Ullrich,
\href{https://doi.org/10.1007/978-3-030-79876-5_37}{\emph{The Lean~4 theorem prover and programming language}},
Automated Deduction---CADE~28, Lecture Notes in Comput. Sci.,
vol.~12699, Springer, Cham, 2021, 625--635.

\bibitem{FT}
W.~Feit and J.~G. Thompson,
\href{https://msp.org/pjm/1963/13-3/index.xhtml}{\emph{Solvability of groups of odd order}},
Pacific J. Math. \textbf{13} (1963), 775--1029.

\bibitem{Glauberman}
G.~Glauberman,
\href{https://doi.org/10.1016/0021-8693(66)90030-5}{\emph{Central elements in core-free groups}},
J. Algebra \textbf{4} (1966), 403--420.

\bibitem{Greer}
M.~Greer,
\href{https://doi.org/10.1080/00927872.2013.791304}{\emph{A class of loops categorically isomorphic to Bruck loops of odd order}},
Comm. Algebra \textbf{42} (2014), 3682--3697.

\bibitem{GKN}
A.~Grishkov, M.~Kinyon and G.~P. Nagy,
\href{https://doi.org/10.1090/S0002-9939-2014-12053-3}{\emph{Solvability of commutative automorphic loops}},
Proc. Amer. Math. Soc. \textbf{142} (2014), 3029--3037.

\bibitem{Humphreys}
J.~E. Humphreys,
\href{https://doi.org/10.1007/978-1-4612-6398-2}{\emph{Introduction to Lie Algebras and Representation Theory}},
Graduate Texts in Mathematics, vol.~9, Springer-Verlag, New York, 1972.

\bibitem{JKV}
P.~Jedlička, M.~K. Kinyon and P.~Vojtěchovský,
\href{https://doi.org/10.1090/S0002-9947-2010-05088-3}{\emph{The structure of commutative automorphic loops}},
Trans. Amer. Math. Soc. \textbf{363} (2011), 365--384.

\bibitem{JKNV}
K.~W. Johnson, M.~K. Kinyon, G.~P. Nagy and P.~Vojtěchovský,
\href{https://doi.org/10.1112/S1461157010000173}{\emph{Searching for small simple automorphic loops}},
LMS J. Comput. Math. \textbf{14} (2011), 200--213.

\bibitem{K}
M.~Kinyon,
\href{https://www.maths.dur.ac.uk/events/Meetings/LMS/2015/PGTS15/talks/0663kiny.pdf}{\emph{Automorphic loops and their associated permutation groups}},
LMS Symposium, Durham, 21 July 2015, lecture slides.

\bibitem{KKPV}
M.~Kinyon, K.~Kunen, J.~D. Phillips and P.~Vojtěchovský,
\href{https://doi.org/10.1090/tran/6622}{\emph{The structure of automorphic loops}},
Trans. Amer. Math. Soc. \textbf{368} (2016), 8901--8927.

\bibitem{Liebeck}
M.~W. Liebeck,
\href{https://www.cambridge.org/core/journals/mathematical-proceedings-of-the-cambridge-philosophical-society/article/abs/classification-of-finite-simple-moufang-loops/02FBE39338FC77C639059653939B48F4}{\emph{The classification of finite simple Moufang loops}},
Math. Proc. Cambridge Philos. Soc. \textbf{102} (1987), 33--47.

\bibitem{Mathlib}
The mathlib Community,
\href{https://doi.org/10.1145/3372885.3373824}{\emph{The Lean mathematical library}},
Proceedings of the 9th ACM SIGPLAN International Conference on Certified
Programs and Proofs, ACM, New York, 2020, 367--381.

\bibitem{V}
P.~Vojtěchovský,
\href{https://arxiv.org/abs/1509.05469}{\emph{Three lectures on automorphic loops}},
Quasigroups Related Systems \textbf{23} (2015), 129--163.

\bibitem{Y}
T.~Yi, \href{https://github.com/TaifengYi/Finite-Simple-Automorphic-Loops/blob/10519ecd142fba056c6e414672b583f1904097c8/docs/LocalDescent.pdf}{\emph{Finite simple automorphic loops and local descent}},
revised manuscript, 2026. The accompanying
\href{https://github.com/TaifengYi/Finite-Simple-Automorphic-Loops/blob/10519ecd142fba056c6e414672b583f1904097c8/docs/Errata.pdf}{errata}
list the corrections incorporated in this revision.\par
{\footnotesize\ttfamily
\href{https://github.com/TaifengYi/Finite-Simple-Automorphic-Loops/blob/10519ecd142fba056c6e414672b583f1904097c8/docs/LocalDescent.pdf}{%
https://github.com/TaifengYi/Finite-Simple-Automorphic-Loops/blob/\newline
10519ecd142fba056c6e414672b583f1904097c8/docs/LocalDescent.pdf}\par}

\end{thebibliography}
\end{document}